\documentclass[11pt]{amsart}
\usepackage{amssymb,amsmath,amsfonts,amsthm}
\usepackage{graphicx}
\graphicspath{ {./images/} }
\usepackage[letterpaper,margin=1in]{geometry}
\usepackage{mathrsfs}
\usepackage{psfrag}
\usepackage{mathtools}
\usepackage{color}
\usepackage{todonotes}
\usepackage{enumitem}
\usepackage{booktabs,array,longtable}

\usepackage{chngcntr}

\theoremstyle{plain}

\newtheorem{theorem}{Theorem}[section]
\newtheorem{lemma}[theorem]{Lemma}
\newtheorem{proposition}[theorem]{Proposition}
\newtheorem{corollary}[theorem]{Corollary}

\theoremstyle{remark}

\newtheorem{definition}[theorem]{Definition}

\newcommand\numberthis{\addtocounter{equation}{1}\tag{\theequation}}

           \def\ea{\end{array}}
          \def\ec{\end{center}}
     \def\ed{\end{description}}
        \def\ee{\end{equation}}
       \def\eea{\end{eqnarray}}
     \def\eeaa{\end{eqnarray*}}
 \def\et{\end{thebibliography}}

\def\R{{\cal R}}

\usepackage{hyperref}
\hypersetup{colorlinks=true, citecolor=green, linkcolor=blue, hypertexnames=false}

\newcommand{\supp}{\mathrm{supp}}

\def\supp{\operatorname{supp}}

\def\R{{\mathbb R}}

\def\Reg{\operatorname{Reg}}

\newcommand{\Nf}{\mathcal N}

\title[The ergodicity of the geodesic flow]{Liouville ergodicity for geodesic flows on complete noncompact surfaces of nonpositive curvature}\author{Yan Mary He}
\address{Department of Mathematics, University of Oklahoma, Norman, OK 73019, USA}
\email{he@ou.edu}
\author{Fang Wang}
\address{School of Mathematical Sciences, Capital Normal University, Beijing 100048, China}
\email{fangwang@cnu.edu.cn}
\author{Fan Yang}
\address{Department of Mathematics, Wake Forest University, Winston-Salem, NC, 27109, USA}
\email{yangf@wfu.edu}
\date{\today}

\thanks{The authors are grateful to Keith Burns for bringing this question to their attention and for providing several helpful references.}

\begin{document}

\begin{abstract}
Let $S$ be a connected surface without boundary with a complete $C^2$ metric of finite area and nonpositive curvature $K\not\equiv0$. We prove that the geodesic flow on $S$ is ergodic for Liouville measure if $\log(1+|K|)$ satisfies a uniform local H\"older estimate and the set of flat vectors has zero Liouville measure. In particular, we show in the appendix that the latter holds if $|K(x)|=O(d(x,Z)^2)$ near the zero set $Z$ of $K$. A global Lipschitz bound on $\log(1+\sqrt{|K|})$ implies both conditions. 
We give various examples, including one where the time-one derivative has infinite logarithmic moment. 
\end{abstract}
\maketitle

\section{Introduction}\label{sec:intro}

Let $S$ be a complete connected surface without boundary. Suppose that
$S$ has finite area and nonpositive Gaussian curvature $K$.
\emph{If $K$ is negative somewhere, must the geodesic flow on $T^1S$
be ergodic with respect to Liouville measure?} In their report on the
1984 MSRI problem session, Burns and Katok \cite[Problem~(2.2), p.~309]{BK}
recorded this question for rank one manifolds of finite volume and
nonpositive curvature, first with a lower curvature bound and then
without one. On a surface, rank one simply means that $K\not\equiv0$.
In this paper we provide a partial positive answer to this question under a mild local $\log$-H\"older regularity assumption for $K$ and its order of vanishing near the flat set. In particular, we allow $\inf_S K=-\infty$.


In their celebrated work, Hedlund \cite{Hedlund} and Hopf \cite{Hopf36} treated the case of
constant negative curvature. In 1939 Hopf \cite{Hopf} proved ergodicity
for complete surfaces of finite area with $-b^2\le K\le-a^2<0$ and
bounded curvature gradient. On closed negatively curved manifolds,
Anosov \cite{Anosov} established the $K$-property in all dimensions.

For closed surfaces of nonpositive
curvature and negative Euler characteristic, Pesin \cite{Pesin}
reduced the ergodicity problem to showing that almost every geodesic
meets $\{K<0\}$. For compact manifolds, this question was recently settled by Rodriguez Hertz,
Rodriguez Hertz and Wu \cite{RHW} for $C^{3+\mathrm{Lip}}$ metrics.

On a noncompact surface a further difficulty arises even when $K<0$
everywhere. By Birkhoff's theorem, almost every geodesic spends a
positive proportion of time in some compact region of negative
curvature. These visits give exponential contraction along stable
leaves. To prove absolute continuity of the holonomies we also have
to estimate the distortion accumulated \emph{between} visits, when
$|K|$ can be arbitrarily large. In Proposition~\ref{prop:no-moment} we
construct a surface for which even the logarithm of the norm of the
time-one derivative fails to be integrable. This prevents us from applying the classical Pesin theory. We explain how to overcome this issue in Section \ref{ss.1.2}.

\subsection{Main results}
Let $S$ be any surface; we write $m$ for normalized Liouville measure on $T^1S$ and $\varphi^t$ for the geodesic flow.

\begin{theorem}\label{th:general}
Let $(S,g)$ be a complete connected $C^2$ Riemannian surface without boundary and of finite positive area. Suppose that $K\le0$ and $K\not\equiv0$. Let $Z=\{x\in S:K(x)=0\}$ and $h=\log(1+|K|)$. Assume that
\begin{enumerate}
\item (Locally $\log$-H\"older curvature) there exist $A<\infty$ and $0<\alpha\le1$ such that
\[
 |h(x)-h(y)|\le A d(x,y)^\alpha 
\]
whenever $d(x,y)\le 1.$
\item (Flat vectors have zero mass) The set $ \Nf\coloneqq\{v:K_v(t)\in Z\ \text{for all }t\in\R\}$
satisfies 
$$
m(\Nf) = 0.
$$
\end{enumerate}
Then the geodesic flow $(\varphi^t)_{t\in\R}$ on $T^1S$ is ergodic with respect to $m$. 
\end{theorem}

Assumption (1) controls how much the curvature can change between nearby orbit segments, including segments that reach regions of large $|K|$. Later in the appendix we will verify Assumption (2) under a local assumption on the curvature near the zero set $Z$. Note that $Z$ itself can have positive area. 

Next we show that the Assumption (1) can be replaced by a global Lipschitz condition, which we will verify for all the examples in Section \ref{sec:examples}.
\begin{corollary}\label{cor:clean}
Let $(S,g)$ be a complete connected surface without boundary, with a $C^2$ Riemannian metric and finite positive area. Suppose $K\le0$ and $K\not\equiv0$. If $\log(1+\sqrt{-K})$ is globally Lipschitz, then Assumption (1) of Theorem \ref{th:general} holds. 
\end{corollary}

\begin{proof}
Put $\kappa=\sqrt{-K}$ and let $L$ be the Lipschitz constant of $\log(1+\kappa)$. For $s\ge0$ the ratio of the derivatives of $\log(1+s^2)$ and $\log(1+s)$ is $2s(1+s)/(1+s^2)\le3$. Thus $h$ is $3L$-Lipschitz. 

\end{proof}

Pollicott and Weiss proved ergodicity for certain incomplete surfaces with prescribed cusp geometry \cite{PW}. Burns, Masur and Wilkinson established a criterion for incomplete negatively curved manifolds and used it to prove that the Weil--Petersson flow is Bernoulli \cite{BMW}. In comparison, our Theorem~\ref{th:general} applies to complete metrics without prescribing a model for the ends.

Another approach was recently developed by Burns, Cliemnhaga, Fisher and Thompson et al.\ in \cite{BCFT}. They proved that for certain Rank one manifolds, the Liouville measure is the unique equilibrium state for the geometric potential, and is therefore ergodic. A similar approached was used by the last named author to study flows with singularities in \cite{PYY25,PYY25a}.

More recently, Wu obtained ergodicity on the whole unit tangent bundle when $\{K<0\}$ has finitely many components \cite{Wu}, and Wu, Liu and Wang extended this criterion to surfaces without focal points \cite{WLW}. Earlier this year, Rodriguez Hertz, Rodriguez Hertz and Wu proved that the flat directions have measure zero for every closed surface of negative Euler characteristic with a $C^{3+\mathrm{Lip}}$ metric of nonpositive curvature. As they observe, Pesin's theorem then gives the Bernoulli property \cite{RHW}. 

In Section~\ref{sec:examples} we first give examples of complete
finite-area surfaces with one cusp. In the doubly exponential cusp
the curvature tends to $-\infty$, while in the polynomial cusp it
tends to zero. An angular perturbation of the latter gives a cusp
with no nonzero Killing field on the end, on which the curvature
still tends uniformly to zero.
On the infinite-genus surface of Proposition~\ref{prop:no-moment},
$\sqrt{-K}$ is globally Lipschitz, yet
\[
   \int_{T^1S}\log^+\|D\varphi^1_v\|\,dm(v)=\infty.
\]
The  geodesic flow is ergodic. For $m$-almost every vector, the
derivative along the unstable Green line grows faster than every
exponential. For any prescribed $0<\alpha<1$, a modification of
this example has the same properties and gives
$\log(1+|K|)$ optimal uniform H\"older exponent $\alpha$ at unit scale.

\subsection{Structure of the proof}\label{ss.1.2}

To prove
ergodicity we use the classical Hopf argument
(Section~\ref{sec:hopf-expanded}). The main task is to establish
a \emph{local product structure} for Liouville measure. More
precisely, we show that every vector has a neighborhood admitting
a flow box in which
\[
 dm\sim d\mu^s\otimes d\mu^u\otimes dt,
\]
where $\mu^s$ and $\mu^u$ are arclength measures on a suitable
pair of strong stable and unstable horocycles.

To obtain the local product structure we need to establish
the absolute continuity of the weak stable and unstable
holonomies. The key observation is that on the universal
cover $M$, two vectors $v,w$ belong to the same weak stable
(unstable) leaf if and only if they share the same future
(past) endpoint on the ideal boundary $\partial_\infty M$.

Now fix two points $p,q\in M$ and consider $T_p^1M$ and
$T_q^1M$ as two transversals to the weak stable foliation.
The holonomy $F:T_p^1M\to T_q^1M$ between these two transversals
can be described as follows. Given $v\in T_p^1M$, first send $v$
to its future endpoint $v^+$, then pull it back to the unique
vector $w\in T_q^1M$ with $w^+=v^+$.

This description suggests a natural way to approximate the
weak stable holonomy. Instead of following the geodesic
$\gamma_v$ all the way to its ideal endpoint $v^+$, we stop
at a sufficiently large time $T$ and put $z_T=\gamma_v(T)$.
This induces a map
\[
 F_T:T_p^1M\longrightarrow T_q^1M,\qquad
 F_T(v)=\overrightarrow{qz_T}.
\]
One can think of $F_T$ as the holonomy along a \emph{fake
weak stable foliation}, where two vectors belong to the same
leaf if their finite forward geodesics all end at $z_T$. The advantage is that for every finite $T$
these fake foliations are $C^1$, so we can compute the
Jacobians of their holonomies explicitly. We refer the readers to the Appendix by Brin in Ballmann~\cite{Ballmann}, Burns-Wilkinson~\cite{BW} and Pacifico-Yang-Yang \cite{PYY25,PYY25a} for more details on using fake leaves to approximate invariant foliations and to obtain holonomy/distortion estimates. 

As $T\to\infty$, the maps $F_T$ converge uniformly to the
true weak stable holonomy $F$. However, uniform limits of
absolutely continuous maps need not be absolutely continuous.
The main difficulty is therefore to obtain a distortion
bound for the holonomies $F_T$ that is uniform in $T$ and in a bounded neighborhood of $q$.
As is often the case in Pesin theory, the distortion bound
will depend on the typical reference vector $v$. In
Section~\ref{sec:visual} we show that such a nonuniform bound
is sufficient to establish absolute continuity, using a
Fatou argument for both $F_T$ and its inverse.

To obtain the distortion bound for $F_T$,
denote by $S_v(T)$ the displacement at $\gamma_v(T)$ by varying the initial angle at $v$. Computing the
angular expansion along the two geodesic segments from $p$
and $q$ to $z_T$, we obtain
\[
 F_T'(v)\asymp
 \frac{S_v(T)}{S_{F_T(v)}(\ell_T)},
 \,\,\, \mbox{ where } \ell_T=d(q,z_T).
\]
We are thus led to a distortion problem, namely,
to compare the expansion along two orbit segments that
approach each other exponentially fast.

This is carried out in Section~\ref{sec:synchronized}.
We first show that almost every geodesic visits some compact
region of strictly negative curvature with positive frequency.
This gives exponential contraction along the strong stable
horocycles, which we then extend to the two finite geodesic
segments ending at $z_T$.

The main difficulty here is that the curvature may be
unbounded, so exponential contraction alone does not give
the required distortion estimate. To overcome this difficulty,
we show that along almost every geodesic
\[
 \log(1+|K(\gamma_v(t))|)=o(t).
\]
Then the H\"older estimate in assumption~(1) implies that the curvature difference along the two segments
decays exponentially fast. Lemma~\ref{lem:dist} then gives
the desired distortion bound using the Riccati equation.

\subsection*{AI Statement}
The authors formulated the research problem and developed the main ideas and initial proof strategy under a slightly stronger regularity assumption on the curvature. Throughout the research process, the authors used ChatGPT (6.0/6.2/6.3 Astra) as a collaborative tool to refine mathematical arguments, carry out detailed derivations, and improve the exposition and organization of the manuscript. A particularly significant contribution of ChatGPT was its assistance in identifying how to weaken the curvature assumptions in the main theorem. The authors consider the resulting extension a substantial improvement over their original result.

The authors retained responsibility for the overall direction of the research throughout the project. They have carefully reviewed the entire manuscript and verified all mathematical arguments and derivations, including those developed with AI assistance. They take full responsibility for the accuracy, originality, and integrity of the final manuscript.

\section{Preliminaries}
\label{sec:prelim}
In this section we recall some basic facts about geodesic flows on surfaces of nonpositive curvature.

\subsection{The geodesic flow and Liouville measure}\label{pre:flow}
Let $(S,g)$ be a complete connected $C^2$ Riemannian surface without boundary and of finite positive area. Suppose that $K\le0$ and $K\not\equiv0$. Set $X\coloneqq T^1S$. For any $v\in X$, let $\gamma_v$ be the unit-speed geodesic with initial velocity $v$, then the geodesic flow $\varphi^t:X\to X$ is defined by the formula 
$$\varphi^t v=\dot\gamma_v(t), \quad \forall t\in\mathbb{R}.$$ 
Since $g$ is $C^2$, the geodesic vector field and its flow are $C^1$. Let $\rho\colon M\to S$ be the universal Riemannian covering and $P\coloneqq d\rho\colon T^1M\to X$ the induced covering. The geodesic flow $\widetilde\varphi^t: T^1M\to T^1M$ generated by the lifted  Riemannian metric satisfies $P\widetilde\varphi^t=\varphi^t P$.

Let $\pi_S\colon T^1S\to S$ and $\pi_M\colon T^1M\to M$ be the footpoint projections, so that $\pi_S\circ P=\rho\circ\pi_M$. Denote the Riemannian distances on $S$ and $M$ by $d_S$ and $d_M$, respectively. When the underlying space is clear, we omit the subscripts from $\pi$ and $d$. 
We use the same symbols for functions on $S$ and their lifts to $M$.

Write $dA_g$ for Riemannian area on $S$ and $A_S$ for its total mass. For $x\in S$ or $x\in M$, let $\lambda_x$ be arclength measure on $T_x^1S$ or $T_x^1M$, respectively, of total mass $2\pi$. For every non-negative Borel function $f$ on $X$, the \emph{normalized Liouville measure} $m$ satisfies
\begin{equation}\label{pre:liouville}
 \int_X f\,dm=\frac1{2\pi A_S}\int_S\int_{T_x^1S}f(v)\,d\lambda_x(v)\,dA_g(x).
\end{equation}
Let $X_0$ be the generator of the flow and $\alpha_v(V)\coloneqq\langle v,d\pi_v V\rangle$ for the canonical contact form. The geodesic flow preserves $\alpha$, and $\alpha(X_0)=1$, $d\alpha(X_0,\cdot)=0$. In particular it preserves $m$, whose density is $|\alpha\wedge d\alpha|/(2\pi A_S)$.

Let $\Sigma\subset X$ be a $C^1$ surface transverse to the flow and let $\iota_\Sigma\colon\Sigma\hookrightarrow X$ be the inclusion. After shrinking $\Sigma$ about a given point, we may choose $\delta>0$ so that
$\Phi\colon\Sigma\times(-\delta,\delta)\to X$, $\Phi(w,t)\coloneqq\varphi^t w$, is a diffeomorphism onto its image. For $\zeta\in T_w\Sigma$ and $a\in\R$ we have
$$
 D\Phi_{(w,t)}(\zeta,a)=D\varphi_w^t\zeta+aX_0(\varphi^t w).
$$
We identify forms on $\Sigma$ with their pullbacks by the projection onto the first factor. Since the flow preserves $d\alpha$ and $d\alpha(X_0,\cdot)=0$, we have $\Phi^*d\alpha=\iota_\Sigma^*d\alpha$. Using invariance of $\alpha$, the identity $\alpha(X_0)=1$ and the density of $m$, we obtain
\begin{equation}\label{pre:flow-box}
 \Phi^*\alpha=dt+\iota_\Sigma^*\alpha,\qquad
 \Phi^* m=d\lambda_\Sigma\,dt,\qquad
 d\lambda_\Sigma\coloneqq\frac{|\iota_\Sigma^*d\alpha|}{2\pi A_S}.
\end{equation}
Consider a local section parametrized by vectors $v(s,\theta)$ based on a unit-speed arc $x(s)$, with $\theta$ the angle in a local orthonormal frame. Here $\iota_\Sigma^*\alpha=\langle v(s,\theta),x'(s)\rangle ds$. Writing $v^\perp\coloneqq\partial_\theta v$, we have $\iota_\Sigma^*d\alpha=\langle v^\perp,x'(s)\rangle\,d\theta\wedge ds$. Thus the \emph{transverse measure} is
$$
 d\lambda_\Sigma=\frac{|\langle v^\perp,x'(s)\rangle|}{2\pi A_S}\,ds\,d\theta.
$$
Since $\Sigma$ is transverse to the geodesic flow, $v(s,\theta)$ is never parallel to $x'(s)$. Hence $\langle v^\perp,x'(s)\rangle\ne0$, and $\lambda_\Sigma$ and $ds\,d\theta$ have the same null sets.

On $T^1M$ let $\widetilde\alpha\coloneqq P^*\alpha$ and define the \emph{lifted Liouville measure} $\widetilde m$ by
$$
 d\widetilde m\coloneqq\frac{|\widetilde\alpha\wedge d\widetilde\alpha|}{2\pi A_S}.
$$
The flow box identities \eqref{pre:flow-box} and the formula for $d\lambda_\Sigma$ in $(s,\theta)$ coordinates hold for the lifted flow with $\widetilde\alpha$ and $\widetilde m$ in place of $\alpha$ and $m$. 
When working on $T^1M$, we also write $\alpha$ for $\widetilde\alpha$.

\subsection{Jacobi fields and Green bundles}\label{pre:jacobi}

Given a $C^1$ curve $v(s)$ in $T^1M$, write $x(s)=\pi v(s)$ and
$v=v(0)$. We identify $v'(0)$ with $(x'(0),D_s v(0))$, where $D_s$
denotes covariant differentiation. The Sasaki norm of this pair is
$(|x'(0)|^2+|D_s v(0)|^2)^{1/2}$. We write $d_{\rm Sas}$ for the
Sasaki distance, $|\cdot|$ for the norm of a vector and $\|\cdot\|$
for the operator norm.

Recall that $D\widetilde\varphi_v^t v'(0)=(J(t),D_tJ(t))$, where
$J(t)=\partial_s\gamma_{v(s)}(t)|_{s=0}$
\cite[Chapter~IV, Lemma~1.13]{Ballmann}. For a parallel unit normal
$n(t)$ along $\gamma_v$, write
\[
 J(t)=a\dot\gamma_v(t)+j(t)n(t),\qquad a=\langle x'(0),v\rangle.
\]
Since the variation is by unit-speed geodesics, $a$ is constant.
The normal component satisfies the Jacobi equation
\begin{equation}\label{pre:jacobi-ode}
 j''+K_v j=0,\qquad K_v(t)=K(\gamma_v(t)),
\end{equation}
with $j(0)=\langle x'(0),n(0)\rangle$ and
$j'(0)=\langle D_s v(0),n(0)\rangle$. Thus on $\ker\alpha_v$ the
derivative of the flow is given by
$(j(0),j'(0))\mapsto(j(t),j'(t))$. Wherever $j>0$, the logarithmic
derivative $u=j'/j$ satisfies the Riccati equation $u'=-K_v-u^2$.

To compute the Jacobian of $F_T$ on a transversal in
Section~\ref{sec:visual}, we use two variations of the segment from
$p=\pi v$ to $z=\gamma_v(T)$.

First fix $p$ and rotate $v$ at unit angular speed towards $n(0)$.
Then $J(T)=S_v(T)n(T)$, where $S_v$ solves \eqref{pre:jacobi-ode}
with initial data $(0,1)$. Since $K\le0$, $S_v$ is positive and
convex for $t>0$. Thus
\begin{equation}\label{geo:radial-lower}
 S_v(t)\ge t,\qquad \frac{S_v'(t)}{S_v(t)}\ge\frac1t,\qquad t>0.
\end{equation}

Next fix $z$ and vary $p$. Write $v_z(x)=\overrightarrow{xz}$ for
the initial unit vector from $x$ to $z$. Put $v(s)=v_z(x(s))$ and
$L(s)=d(x(s),z)$. Differentiating $\gamma_{v(s)}(L(s))=z$ gives
$J(T)=-L'(0)\dot\gamma_v(T)$, so $j(T)=0$.
Let $j_{v,T}$ solve \eqref{pre:jacobi-ode} with $j_{v,T}(0)=1$ and
$j_{v,T}(T)=0$. Then $j(t)=j(0)j_{v,T}(t)$. In particular, writing
$u_T^s(v)=j_{v,T}'(0)$, we have
\[
 D_e v_z=u_T^s(v)\big(e-\langle e,v\rangle v\big),\qquad e\in T_pM.
\]

When we fix the ideal endpoint $v^+$, the role of $j_{v,T}$ is played
by the unique bounded solution $j_v^s$ of \eqref{pre:jacobi-ode} on
$[0,\infty)$ with $j_v^s(0)=1$ \cite[Lemma~2.2]{HI}. Put
$u^s(v)=(j_v^s)'(0)$ and $u^u(v)=-u^s(-v)$. These functions descend to $X$.

Recall that $v$ is \emph{flat} if $K_v(t)=0$ for every $t\in\R$.
We denote the set of flat vectors by $\Nf$ and the \emph{regular set}
by $\Reg=X\setminus\Nf$.

\begin{lemma}\label{lem:green}
The slopes $u^s$ and $u^u$ are continuous on $X$.
\begin{enumerate}[label=\textup{(\roman*)},leftmargin=*,itemsep=2pt]
\item For every $v\in X$ and $T>0$,
\begin{equation}\label{geo:green-limit}
 0\le u^s(v)-u_T^s(v)
 =\frac{j_v^s(T)}{S_v(T)}
 =\int_T^\infty\frac{dr}{S_v(r)^2}\le\frac1T.
\end{equation}
\item $j_v^s$ is positive, convex and non-increasing on $[0,\infty)$.
For $t\ge1$,
\[
 j_v^s(t)+|(j_v^s)'(t)|\le j_v^s(t-1)\le1.
\]
\item $u^s(v)\le0$, with equality if and only if $K_v(t)=0$ for all
$t\ge0$. Thus $u^s(v)<0$ if $K(\pi v)<0$, and $\Reg=\{u^s<u^u\}$.
\end{enumerate}
\end{lemma}

\begin{proof}
The first assertion of \textup{(ii)} is classical
\cite[Chapter~IV, Lemma~2.3 and Proposition~2.8]{Ballmann}. Convexity
gives $j_v^s(t-1)\ge j_v^s(t)-(j_v^s)'(t)$ and also implies that
$u^s(v)=0$ precisely when $j_v^s\equiv1$ on $[0,\infty)$. This proves
\textup{(ii)} and \textup{(iii)} (see also \cite[Lemma~3.3]{BCFT}).

For \textup{(i)}, $j_v^s$ and $j_{v,T}$ agree at zero, so
\[
 j_v^s(t)-j_{v,T}(t)=\big(u^s(v)-u_T^s(v)\big)S_v(t).
\]
Taking $t=T$ gives $u^s(v)-u_T^s(v)=j_v^s(T)/S_v(T)\le1/T$.
The integral formula follows from the Wronskian identity
$(j_v^s/S_v)'=-1/S_v^2$ \cite[p.~443]{Eberlein1973}. Thus $u^s$
is a uniform limit of the continuous functions $u_T^s$.
\end{proof}

The \emph{Green bundles} $E^s(v)$ and $E^u(v)$ are the lines in
$\ker\alpha_v$ of slopes $u^s(v)$ and $u^u(v)$, respectively.
By uniqueness, $j_{\varphi^t v}^s(r)=j_v^s(t+r)/j_v^s(t)$ for
$r,t\ge0$. Hence $(j_v^s)'(t)=u^s(\varphi^t v)j_v^s(t)$, giving
invariance of $E^s$ and, by time reversal, of $E^u$.

\begin{lemma}\label{lem:regular-set-connected}
The regular set $\Reg$ is open and path connected.
\end{lemma}

\begin{proof}
Openness follows from Lemma~\ref{lem:green}. The flow saturations of
$T_p^1S$ with $K(p)<0$ are path connected and cover $\Reg$. Any two
intersect along the orbit of a geodesic joining their basepoints.
\end{proof}

\subsection{The ideal boundary and horocycles}\label{pre:endpoints}

Recall that the distance between geodesics in $M$ is convex
\cite[Chapter~I, Proposition~5.4]{Ballmann}. Thus for constant-speed
segments $c_0,c_1\colon[0,1]\to M$ and $a\in[0,1]$,
\begin{equation}\label{geo:convex}
 d(c_0(a),c_1(a))\le (1-a)d(c_0(0),c_1(0))+a\,d(c_0(1),c_1(1)).
\end{equation}

Two unit-speed rays are equivalent if they stay a bounded distance
apart. The space of equivalence classes is the \emph{ideal boundary}
$\partial_\infty M$.
We write $v^\pm$ for the future and past endpoints of $\gamma_v$.
With the cone topology, $E_x\colon T_x^1M\to\partial_\infty M$,
$E_x(v)=v^+$, is a homeomorphism for every $x\in M$. Write
$v_\xi(x)=e_x(\xi)=E_x^{-1}(\xi)$. Both $v\mapsto v^\pm$ and
$(x,\xi)\mapsto v_\xi(x)$ are continuous
\cite[Chapter~II, Section~2]{Ballmann}.

The weak stable leaf with future endpoint $\xi$ is the graph of
$x\mapsto v_\xi(x)$. To describe the strong stable horocycles on this
leaf, let $c_\xi$ be the ray from a fixed $p_*\in M$ to $\xi$ and
consider the \emph{Busemann function}
\[
 b_\xi(x)=\lim_{T\to\infty}\big(d(x,c_\xi(T))-T\big).
\]

\begin{lemma}\label{lem:busemann}
The map $\xi\mapsto b_\xi$ is continuous in the $C^2_{\rm loc}$
topology. Moreover,
\begin{equation}\label{geo:busemann}
 \nabla b_\xi=-v_\xi,\qquad |\nabla b_\xi|=1,\qquad
 \nabla^2 b_\xi=-u^s(v_\xi)(g-db_\xi\otimes db_\xi).
\end{equation}
\end{lemma}

\begin{proof}
Following \cite[Proposition~3.1]{HI}, put $z=c_\xi(T)$,
$\ell=d(x,z)$ and $b_{\xi,T}(x)=\ell-T$. The field $v_z$ is $C^1$
away from $z$. By the first variation formula and the calculation
with $z$ fixed in Section~\ref{pre:jacobi},
\[
 \nabla b_{\xi,T}=-v_z,\qquad
 \nabla^2 b_{\xi,T}=-u_\ell^s(v_z)(g-db_{\xi,T}\otimes db_{\xi,T}).
\]
Since $v_z\to v_\xi$ and $\ell\to\infty$ locally uniformly,
\eqref{geo:green-limit} gives $u_\ell^s(v_z)\to u^s(v_\xi)$ locally
uniformly as well. This proves \eqref{geo:busemann}. Continuity in
$\xi$ follows from these formulas and $b_\xi(p_*)=0$.
\end{proof}

For $v^+=\xi$ and $v^-=\eta$ we have
\[
 b_\xi(\gamma_v(t))=b_\xi(\pi v)-t,\qquad
 b_\eta(\gamma_v(t))=b_\eta(\pi v)+t.
\]
The \emph{strong stable horocycle} through $v$ is the graph of $v_\xi$
over the level set of $b_\xi$ through $\pi v$. Thus the time shift
taking $v_\xi(q)$ to the strong stable horocycle of $v_\xi(p)$ is
$\delta_q=b_\xi(q)-b_\xi(p)$, with $|\delta_q|\le d(p,q)$.

By \eqref{geo:busemann} the tangent plane to the weak stable leaf is
given by $j'(0)=u^s(v)j(0)$. On the strong stable horocycle we also
have $a=0$, so its tangent line is $E^s(v)$. The unstable case
follows by time reversal.

\section{Contraction and distortion along a typical geodesic}\label{sec:synchronized}
We first show in Lemma \ref{l.4.2} that $m$-almost every $v\in T^1S$ visits the negative curvature set with positive frequency, and $h = \log(1+|K|) $ grows sublinearly.  
Fix such a geodesic ray $\gamma$ with forward endpoint $\xi$. In Lemma~\ref{lem:sync} we show that for any orbit starts at a nearby point $q$ and has the same ideal endpoint $\xi$ (i.e., in the same weak stable horocycle), the distance between the two geodesics decays exponentially in time with constants depending on $\gamma$. Then in Lemma~\ref{lem:dist}, instead of considering the geodesic ray at $q$ with ideal endpoint $\xi$, we consider a fintie geodesic segment from $q$ to $ z = \gamma(T)$ for sufficiently large $T$ and prove that the distance between these geodesic segments shrinks exponentially fast. This can be seen as contraction along fake leaves as described in Section \ref{ss.1.2} and will be used to obtain distortion bound on the curvature difference along these two segments, which is then converted to distortion bounds on $S_v$.

A key observation is that all constants in this section depends on the initial forward good geodesic ray $\gamma$ and the radius $D$, but not on the choice of $q\in \overline B(p,D)$.

\subsection{Typical orbits are forward good} 
Choose a countable cover of $\{K<0\}$ by open sets $U\subset S$, each equipped with an open neighborhood $W$ with compact closure, such that $U\subset \overline U\subset  W\subset \overline W\subset \{K<0\}$. For a ray $\gamma$ in $M$, put
\[
 A_U(t;\gamma)=\int_0^t \mathbf 1_U(\rho\gamma(s))\,ds.
\]
Here recall that $\rho: M\to S$ is the projection from the universal covering $M$ to $S$.
$A_U$ tracks the time that the forward orbit spends in $U$ up to time $t$.
\begin{definition}
A geodesic $\gamma$ is called \emph{forward good} if
\begin{equation}\label{geo:good-orbit}
 \lim_{t\to\infty} \frac{A_U(t;\gamma)}t=\theta>0
 \,\,\text{for some }U,\,\,\mbox{and }
 \lim_{t\to\infty}\frac{h(\gamma(t))}{t}=0 .
\end{equation}
\end{definition}
We call a vector backward good when its reversal is forward good. Below in Lemma \ref{lem:sync} we will show that being forward good implies certain contraction. This will lead to a uniform finite-time distortion estimate (Lemma~\ref{lem:dist}) where the growth estimate for $h=\log(1+|K|)$ enters. Such a distortion estimate will be used in the next section to obtain equivalence between visual measures at different reference points with almost all directions being forward good. 

We verify that being forward-good holds for $m$-almost every vector downstairs, and hence for every lift of such a vector. The same conclusion holds for backward-good vectors by reversing the time. 

\begin{lemma}[Almost every direction is forward-good]\label{l.4.2}
    Under the assumptions of Theorem \ref{th:general}, $m$-almost every vector is forward good.
\end{lemma}
\begin{proof}
First fix $U$ as before and apply the Birkhoff ergodic theorems to $\mathbf 1_{\pi^{-1}U}$. Recall that $\pi:X = T^1S \to S$ is the bundle projection. We obtain $\lim_{t\to\infty} \frac1t A_U = g_U:=\mathbb E_m[\mathbf 1_{\pi^{-1}U}\mid\mathcal I]$ almost everywhere, where $\mathcal I$ is the flow-invariant $\sigma$-algebra. In particular,
\[
 m\big(\pi^{-1}U\cap\{g_U=0\}\big)=\int_{\{g_U=0\}}g_U\,dm=0 .
\]
This shows that almost every vector over $U$ visits $U$ with positive frequency. A regular geodesic passes through one of these open sets $U$ at some rational time, and we may discard the rational time translates of the exceptional null sets for the countably many sets $U$. The frequency is unchanged by a fixed time translation, and so the conclusion follows on the regular set, which has full measure by Assumption (2) of Theorem \ref{th:general}.

For the growth estimate of $h$, let $f=\varphi^1$ and $H=h\circ\pi$ on $T^1S$. The unit-scale hypothesis in Theorem~\ref{th:general} gives $|H\circ f-H|\le A$. Birkhoff ergodic theorem then shows that
\[
 \frac1n\sum_{j=0}^{n-1}(H\circ f-H)(f^j v)
   =\frac{H(f^n v)-H(v)}n
\]
converges. 
Though $H$ may not be bounded, almost every $v$ returns infinitely often to a set $\{H\le k\}$ containing $v$, by recurrence applied to each positive integer $k$. For a fixed $k$, along a sequence of such returns, the quotient tends to zero, and hence along all $n$. For non-integer $t$ it holds that $|H(\varphi^t v)-H(f^n v)|\le A$ where $n= \lfloor t\rfloor$, and the same conclusion follows. 
\end{proof}

\subsection{Contraction between geodesics with a common future endpoint}
In the next lemma $\overline B(p,r)$ denotes the closed ball at $p$ of radius $r$.
\begin{lemma}\label{lem:sync}
Let $\gamma$ be a forward good geodesic ray from $p$ to $\xi\in\partial_\infty M$, and let $D<\infty$. For each $q\in\overline B(p,D)$ denote by $\sigma_q$ the complete unit-speed geodesic with $\sigma_q(0)=q$ and $\sigma_q^+=\xi$. Put $\delta_q=b_\xi(q)-b_\xi(p)$. Then, there are constants $C,\beta>0$, depending only on $\gamma$ and $D$, such that for every $t\ge0$ and every $q\in\overline B(p,D)$, one has
\begin{align*}
 d\big(\gamma(t),\sigma_q(t+\delta_q)\big)&\le C e^{-\beta t},\\
 d_{\rm Sas}\big(\dot\gamma(t),\dot\sigma_q(t+\delta_q)\big)&\le C e^{-\beta t}.
\end{align*}
Here $d_{\rm Sas}$ is the Sasaki distance on $T^1M$.
\end{lemma}

We briefly explain the idea of the proof. First, connect the points $\gamma(t)$ and $F_\xi^{t+\delta_q}(q)$ via a curve in the same Busemann level. Being forward good implies that $\gamma$ visits $U$ infintiely often. For initial visits to $U\subset W$, the length of the connecting curve shrinks by a uniform amount (this is because the fly time from $U$ to $W^c$ is bounded away from zero) and does not increase between subsequent visits since $K\le 0$. Once the length of the connecting curve is small enough so that it is entired in $W$, the length shrinks by a uniform factor for each subsequent visit. Then, positivity of the frequency of visits to $U$ leads to an exponential decay of the length.

\begin{proof}
Recall that $e_x(\xi)$ is the unit direction selected by $x,\xi$, and write $F_\xi^t(x)=\gamma_{e_x(\xi)}(t)$. The identity $b_\xi(F_\xi^t x)=b_\xi(x)-t$ puts the points $\gamma(t)$ and $F_\xi^{t+\delta_q}(q)$ on the same Busemann level, since
\[
 b_\xi(F_\xi^{t+\delta_q}(q)) = b_\xi(\sigma_q(t+\delta_q))=b_\xi(q)-t-\delta_q=b_\xi(p)-t=b_\xi(\gamma(t)).
\]
We first connect these two points by a curve in this level set and estimate how its length changes over $t$.

Let $c_q:[0,1]\to M$ parametrize the geodesic segment from $p$ to $q$ at constant speed. Define the projection onto the level through $p$ and the evolved curve by
\[
 \Pi(x)=F_\xi^{b_\xi(x)-b_\xi(p)}(x),\qquad
 x_q(t,s)=F_\xi^t(\Pi(c_q(s))),\qquad 0\le s\le1.
\]
In particular we have $x_q(t,0)=\gamma(t)$ and $x_q(t,1)=\sigma_q(t+\delta_q)$. See Figure \ref{fig:three-rays1}.

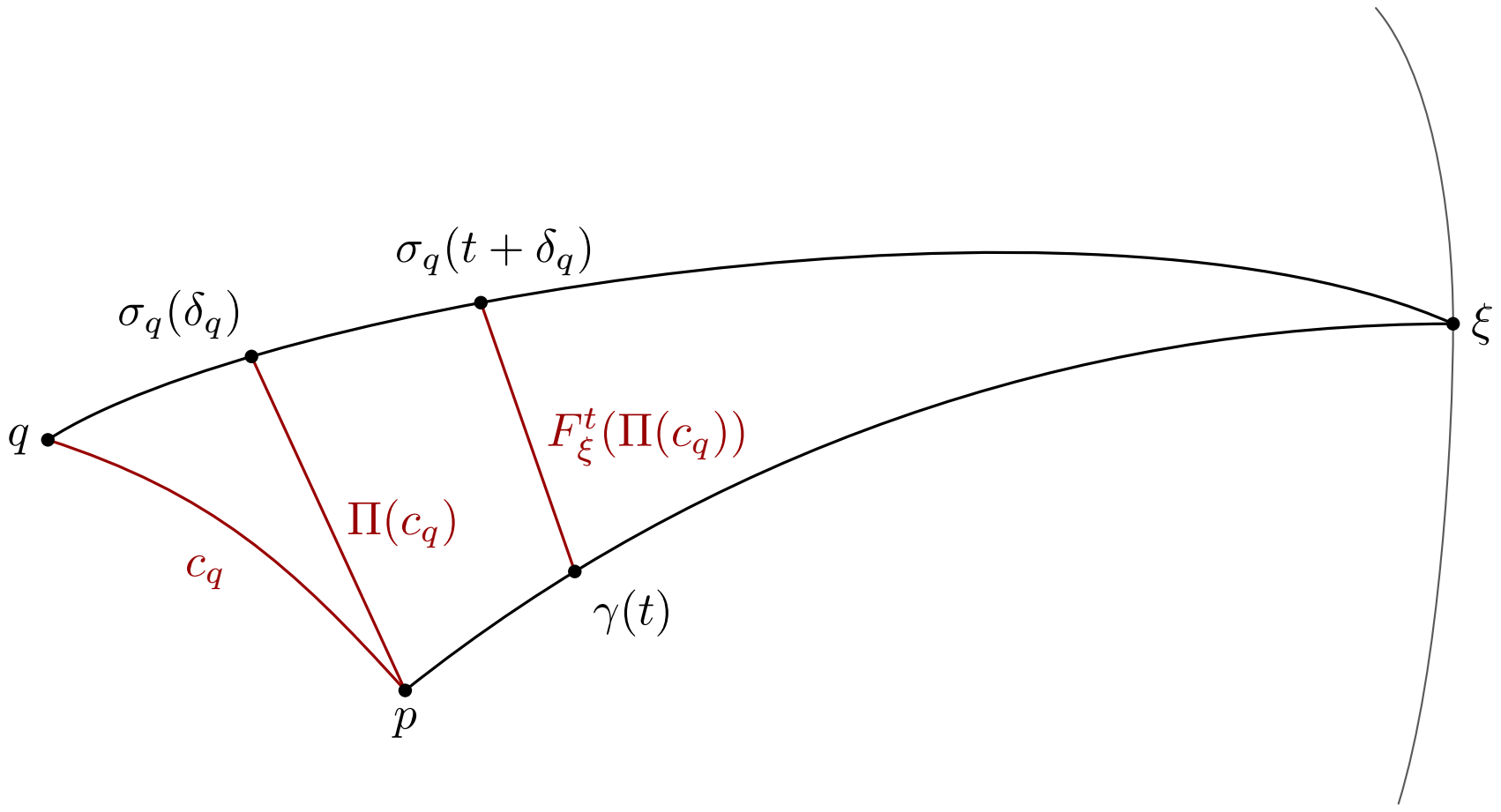
\begin{figure}[htbp]
\centering
\begin{tikzpicture}[font=\small, line cap=round, line join=round,
  ray/.style={black,semithick}, hor/.style={red!60!black,semithick}]
  \coordinate (q) at (0,1.88);
  \coordinate (p) at (2.68,0);
  \def\rayradius{12.608cm}
  \def\pangle{128.567}
  \def\xangle{121.50}
  \path (p) arc (\pangle:90:\rayradius) coordinate (xi);
  \path (p) arc (\pangle:\xangle:\rayradius) coordinate (gt);

  \draw[black!65] (10.13,-.85) .. controls (10.44,.15) and (10.54,1.90)
    .. (xi) .. controls (10.54,3.65) and (10.36,4.65) .. (9.96,5.12);
  \draw[ray] (q) .. controls (1.55,2.90) and (7.85,3.95) .. (xi)
    coordinate[pos=.21] (a0) coordinate[pos=.37] (at);
  \draw[ray] (p) arc (\pangle:90:\rayradius);

  \draw[hor] (q) to[out=-18,in=132] node[midway,below left] {$c_q$} (p);
  \draw[hor] (p) -- node[midway,right] {$\Pi(c_q)$} (a0);
  \draw[hor] (gt) -- node[midway,right] {$F_\xi^t(\Pi(c_q))$} (at);

  \foreach \pt in {p,q,gt,xi,a0,at} \fill (\pt) circle (1.45pt);
  \node[left]        at (q)  {$q$};
  \node[below]       at (p)  {$p$};
  \node[right]       at (xi) {$\xi$};
  \node[above left,xshift=2pt] at (a0) {$\sigma_q(\delta_q)$};
  \node[above,xshift=3pt,yshift=2pt] at (at) {$\sigma_q(t+\delta_q)$};
  \node[below right] at (gt) {$\gamma(t)$};
\end{tikzpicture}
\caption{The projected arc $\Pi(c_q)$ joins $p$ to $\sigma_q(\delta_q)$
and has length $L_q(0)$. Its image under $F_\xi^t$ joins $\gamma(t)$
to $\sigma_q(t+\delta_q)$. If $\rho\gamma(t)\in U$ then its length must shrink first by a uniform amount $c_0$, then by a uniform factor once the total length is sufficiently small.}
\label{fig:three-rays1}
\end{figure}

Denote by $J_q(t,s)=|\partial_s x_q(t,s)|$ the speed of the joining curve at time $t$ and by $L_q(t)=\int_0^1J_q(t,s)\,ds$ its length. The projection $\Pi$ is $C^1$ by \eqref{geo:busemann}, and $c_q([0,1])\subset\overline B(p,D)$. Thus
\[
 L_q(0)\le D\cdot \sup_{x\in\overline B(p,D)}\|D\Pi(x)\|\le L_*,
\]
where $ L_*:=1+D\cdot \sup_{x\in\overline B(p,D)}\|D\Pi(x)\|<\infty.$

\smallskip\noindent\emph{Contraction during one visit to $U$.}
Fix $q$ and let $w_q(t,s)=\partial_t x_q(t,s)=-\nabla b_\xi(x_q(t,s))$.
For any parameter interval $I\subset[0,1]$, we write
$\ell_t(I)=\int_I J_q(t,s)\,ds$ for the length of $x_q(t,I)$.
Put $V=\partial_s x_q$. Since $b_\xi(x_q(t,s))=b_\xi(p)-t$, we have
$db_\xi(V)=0$. By \eqref{geo:busemann},
\[
 \tfrac12\partial_t J_q^2=\langle D_s\partial_t x_q,V\rangle
 =-\nabla^2 b_\xi(V,V)=u^s(w_q(t,s))J_q^2.
\]
Solving at fixed $s$ gives, for $h\ge0$,
\[
 J_q(t+h,s)=J_q(t,s)\exp\!\left(\int_t^{t+h}u^s(w_q(a,s))\,da\right)
 \le J_q(t,s).
\]
In particular, $\ell_{t+h}(I)\le\ell_t(I)$ for every $I$.

Take $U\subset\overline U\subset W\subset \overline W\subset\{K<0\}$ as in \eqref{geo:good-orbit}.
The stable slope is continuous and strictly negative over $\overline W$
(Section~\ref{pre:jacobi}), so
$\sigma:=-\max_{T^1S|_{\overline W}}u^s>0$.
Choose $r_0,\tau_0>0$ with $r_0+\tau_0<d_S(\overline U,S\setminus W)$.
Suppose $\rho\gamma(t)\in U$. Take any subarc $x_q(t,I)$ starting at
$\gamma(t)$, where $I=[0,s_0]$ and $\ell_t(I)\le r_0$.
For $s\in I$ and $0\le r\le\tau_0$, unit speed in $t$ gives
\begin{align*}
 d_S\bigl(\rho x_q(t+r,s),\rho\gamma(t)\bigr)
 &\le d_M\bigl(x_q(t+r,s),x_q(t,s)\bigr)
     +d_M\bigl(x_q(t,s),\gamma(t)\bigr)\\
 &\le r+\ell_t(I)\\
 &\le\tau_0+r_0.
\end{align*}
Hence $\rho x_q(t+r,s)\in W$ throughout this time interval. On the
chosen subarc we obtain
\begin{equation}\label{geo:shrink}
 \ell_{t+\tau_0}(I)
 =\int_I J_q(t,s)\exp\!\left(\int_t^{t+\tau_0}u^s(w_q(a,s))\,da\right)ds
 \le e^{-\sigma\tau_0}\ell_t(I).
\end{equation}

\smallskip\noindent\emph{Step 1. Finitely many visits reduce the length below $r_0$.}
At a visit time $t$ with $L_q(t)\ge r_0$, choose $I=[0,s_0]$ so that
$\ell_t(I)=r_0$. By \eqref{geo:shrink} and nonexpansion of the
complementary subarc,
\[
 L_q(t+\tau_0)
 \le e^{-\sigma\tau_0}r_0+\bigl(L_q(t)-r_0\bigr)
 =L_q(t)-c_0 
\]
where $c_0=r_0(1-e^{-\sigma\tau_0})>0.$ In other words, each visit to $U$ reduces the length by at least $c_0$ provided $L_q(t)\ge r_0$. Next we establish the existence of $t_*>0$, independent of $q$, such that $L_q(t_*)<r_0$ for every $q\in\overline B(p,D)$. 

Choose $N$ with $Nc_0>L_*$.
Since $\rho\gamma$ visits $U$ at arbitrarily large times, choose $N$
visit times $t_1<\cdots<t_N$ with $t_{j+1}\ge t_j+\tau_0$.
Put $t_*=t_N+\tau_0$, independently of $q$.
If $L_q(t_*)\ge r_0$, monotonicity would give $L_q(t_j)\ge r_0$ at
every selected visit, hence $L_q(t_*)\le L_*-Nc_0<0$.
Thus $L_q(t_*)<r_0$ for every $q\in\overline B(p,D)$.

\smallskip\noindent\emph{Step 2. Exponential contraction of the whole arc beyond time $t_*$.}
For $a\ge t_*$ and every $s\in[0,1]$,
$d_S(\rho x_q(a,s),\rho\gamma(a))\le L_q(a)<r_0$.
Consequently, whenever $\rho\gamma(a)\in U$, the whole arc projects into
$W$. Recall that $A(t)=\int_0^t\mathbf 1_U(\rho\gamma(a))\,da$.
Using $u^s\le-\sigma$ on these visits and $u^s\le0$ at all other times gives, for $t\ge t_* $,
\[
 \begin{aligned}
 L_q(t)
 &=\int_0^1 J_q(t_*,s)
       \exp\!\left(\int_{t_*}^t u^s(w_q(a,s))\,da\right)ds\\
 &\le L_q(t_*)\exp\bigl(-\sigma[A(t)-A(t_*)]\bigr).
 \end{aligned}
\]
Since $A(t)/t\to\theta>0$, for all sufficiently large $t$ one has
$A(t)\ge\theta t/2$. With $\beta=\sigma\theta/2$ and $L_q(t)\le L_*$
on the remaining bounded interval, we obtain
$d_M(\gamma(t),\sigma_q(t+\delta_q))\le L_q(t)\le C_0e^{-\beta t}$
for all $t\ge0$, with $C_0$ independent of $q$.

\smallskip\noindent\emph{Contraction of the velocity vectors.}
Lift the joining curve by $s\mapsto w_q(t,s)$. Its tangent vector has horizontal component $\partial_s x_q$ and vertical component $D_s w_q=D_t\partial_s x_q$. For fixed $s$ the normal Jacobi field $\partial_s x_q$ is a nonnegative scalar multiple of a parallel unit normal after choosing the normal in its initial direction. Consequently the Sasaki speed is $\big(J_q^2+(\partial_t J_q)^2\big)^{1/2}$, also at parameters where the field vanishes identically. The Jacobi equation gives $\partial_t^2 J_q=-K(x_q)J_q\ge0$. Since $J_q$ is decreasing and convex, for $t\ge1$,
\[
 0\le -\partial_t J_q(t,s)
 \le \int_{t-1}^{t}-\partial_\tau J_q(\tau,s)\,d\tau
 =J_q(t-1,s)-J_q(t,s).
\]
We can now estimate the entire lifted curve by the base curve one unit of time earlier. Indeed,
\begin{align*}
 d_{\rm Sas}\big(\dot\gamma(t),\dot\sigma_q(t+\delta_q)\big)
 &\le\int_0^1\big(J_q(t,s)-\partial_t J_q(t,s)\big)\,ds\\
 &\le L_q(t-1)\le C_0e^{\beta}e^{-\beta t}.
\end{align*}
On $[0,1]\times\overline B(p,D)$ the distance on the left is continuous in $(t,q)$ and therefore bounded. Increasing $C$ gives both conclusions.
\end{proof}

\subsection{Distortion along two segments with a common terminal point}

Fix $p$ and let $z$ be on a good ray from $p$ to some ideal endpoint $\xi$. For $q\in \overline B(p,D)$ fix the geodesic segment $qz$.
The goal of this section is to compare the transverse expansion at $z$ produced by rotating the segment $pz$ at $p$ with the expansion produced by rotating $qz$ at $q$. The uniformity over $z$ and $q$ will be needed when we estimate the inverse of the visual projection in Section~\ref{sec:visual}.

\begin{lemma}[Distortion along finite geodesic segments at a common terminal point]\label{lem:dist}
Let $\gamma$ be a forward good geodesic ray from $p$ and $D\ge0$. Then there exist $T_0>D$ and $C\ge1$, depending only on $\gamma,D$, with the following property. For every $T\ge T_0$ and every $q\in\overline B(p,D)$, set
\[
 z=\gamma(T),\qquad \ell=d(q,z),\qquad w=\overrightarrow{qz}.
\]
Then, for $v = \Dot\gamma(0),$ it holds that 
\begin{equation}\label{rad:ratio}
 C^{-1}\le \frac{S_w(\ell)}{S_v(T)}\le C .
\end{equation}
\end{lemma}

\begin{proof}

For $T>D+1$, the difference
$\Delta=\ell-T$ satisfies $|\Delta|\le d(p,q)\le D$. To bound $S_w(\ell)/S_v(T)$
from above and below, it suffices to bound
$|\log S_w(\ell)-\log S_v(T)|$ independently of $q$ and $T$.
We achieve this by controling the integral of the difference of the log derivatives.
For $D+1\le t\le T$, we will compare the log derivatives at the points
\[
 x(t)=\gamma(t),\qquad y(t)=\gamma_w(t+\Delta),
\]
which have equal distances to $z$ (see Figure \ref{fig:three-rays2}):
\[
 d(x(t),z)=T-t=\ell-(t+\Delta)=d(y(t),z).
\]

\begin{figure}[htbp]
\centering
\begin{tikzpicture}[font=\small, line cap=round, line join=round,
  ray/.style={black,semithick},
  hor/.style={red!60!black,semithick},
  seg/.style={blue!65!black,semithick},
  tail/.style={blue!65!black,line width=1.35pt}]
  \coordinate (q) at (0,1.88);
  \coordinate (p) at (2.68,0);
  \def\rayradius{12.608cm}
  \def\pangle{128.567}
  \def\xangle{121.50}
  \def\zangle{100.50} 
  \path (p) arc (\pangle:90:\rayradius) coordinate (xi);
  \path (p) arc (\pangle:\xangle:\rayradius) coordinate (x);
  \path (p) arc (\pangle:\zangle:\rayradius) coordinate (z);
  \def\finitepath{(q) to[bend left=12] (z)}
  \path (q) to[bend left=12] coordinate[pos=.43] (y) (z);

  \draw[black!65] (10.13,-.85) .. controls (10.44,.15) and (10.54,1.90)
    .. (xi) .. controls (10.54,3.65) and (10.36,4.65) .. (9.96,5.12);
  \draw[ray] (q) .. controls (1.55,2.90) and (7.85,3.95) .. (xi)
    coordinate[pos=.21] (a0) coordinate[pos=.37] (at)
    coordinate[pos=.757] (aT);

  \draw[hor] (q) to[out=-18,in=132] (p);
  \draw[hor] (p) -- (a0);
  \draw[hor] (x) -- (at);
  \draw[hor] (z) -- (aT);

  \draw[ray] (p) arc (\pangle:90:\rayradius);
  \draw[tail] (x) arc (\xangle:\zangle:\rayradius);
  \draw[seg] \finitepath;
  \begin{scope}
    \clip (y |- p) rectangle (10.7,5);
    \draw[tail] \finitepath;
  \end{scope}
  \path (q) to[bend left=12] node[pos=.25,below,blue!65!black] {$\gamma_w$} (z);
  \node[blue!65!black] at (5.70,2.15) {$T-t$};

  \foreach \pt in {p,q,x,y,z,xi,a0,at,aT} \fill (\pt) circle (1.45pt);
  \node[left]        at (q)  {$q$};
  \node[below]       at (p)  {$p$};
  \node[right]       at (xi) {$\xi$};
  \node[above left,xshift=2pt] at (a0) {$\sigma_q(\delta_q)$};
  \node[above,xshift=3pt,yshift=2pt] at (at) {$\sigma_q(t+\delta_q)$};
  \node[above left,xshift=20pt,yshift=2pt] at (aT) {$\sigma_q(T+\delta_q)$};
  \node[below,xshift=9pt]       at (y)  {$y(t)$};
  \node[below right] at (x)  {$x(t)=\gamma(t)$};
  \node[below,xshift=-3pt,yshift=-1.5pt] at (z)  {$z=\gamma(T)$};
\end{tikzpicture}
\caption{The rays from $p$ and $q$ have the same ideal endpoint $\xi$.
The red arcs through $p$, $x$ and $z$ are $\Pi(c_q)$ and its images
at times $t$ and $T$, respectively. On the segment from $q$ to $z$,
the point $y=\gamma_w(t+\Delta)$ is chosen so that the two bold
segments satisfy $d(y,z)=d(x,z)=T-t$.}
\label{fig:three-rays2}
\end{figure}
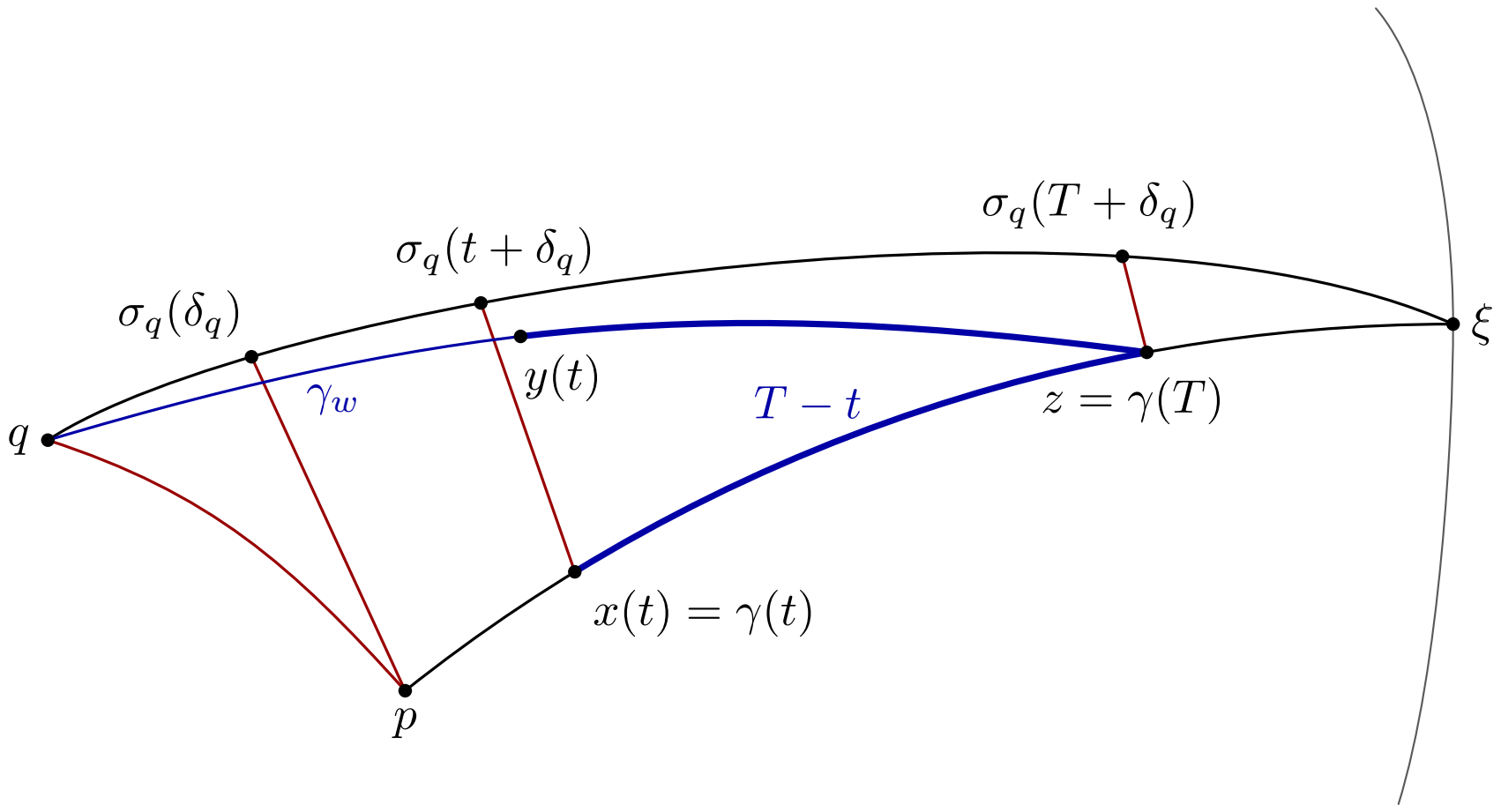

For this purpose, set
\[
 a(t)=\frac{S_v'(t)}{S_v(t)},\,\,\,
 b(t)=\frac{S_w'(t+\Delta)}{S_w(t+\Delta)},\,\,\,\,\,
 Y(t)=a(t)-b(t)=\frac{d}{dt}\log\frac{S_v(t)}{S_w(t+\Delta)}.
\]
Integrating $Y$ from $T_0$ to $T$ gives 
\begin{equation}\label{e.Y}
 \log\frac{S_v(T)}{S_w(\ell)}
 =\log\frac{S_v(T_0)}{S_w(T_0+\Delta)}+\int_{T_0}^T Y(t)\,dt.
\end{equation}
The first term is uniformly bounded for each fixed $T_0$, since
$(w,T_0+\Delta)$ ranges in the compact set
$T^1M|_{\overline B(p,D)}\times[T_0-D,T_0+D]$, where $S_u(r),S'_u(r)$
depend continuously on $(u,r)$ and $S_u(r)\ge r>0$. Below we control the remaining integral.

Since $S_v$ and $S_w$ satisfy the Jacobi equation,
 $a$ and $b$ satisfy the Riccati equation:
\[
 a'=-a^2-K(x(t)),\qquad b'=-b^2-K(y(t)).
\]
Subtracting these two equations, we obtain
\[
 Y'+(a+b)Y=K(y(t))-K(x(t)) : = \mathcal E_{q,T}(t).
\]

\smallskip \noindent {\em Step 1. A piori bound on the homogeneous solution.}
First consider the homogeneous equation 
$$
Y ' +(a+b)Y = 0.
$$
The solution with value $1$ at time $s$ is given by
\[
 P(s,t)=\exp\!\left(-\int_s^t(a(r)+b(r))\,dr\right).
\]
For any unit vector $u$, the radial Jacobi field $S_u$ is
convex, and therefore $S_u(r)\le rS'_u(r)$
for $r>0$. In particular,
\[
 a(r)+b(r)\ge\frac1r+\frac1{r+\Delta}\ge\frac2{r+D}.
\]
It follows that
\[
 P(s,t)\le\exp\!\left(-2\int_s^t\frac{dr}{r+D}\right)
 =\frac{(s+D)^2}{(t+D)^2},
\]
and therefore, 
\begin{equation}\label{e.homogeneous}
 \int_s^T P(s,t)\,dt
 \le (s+D)^2\int_s^\infty\frac{dt}{(t+D)^2}=s+D.  
\end{equation}

\smallskip\noindent
\emph{Step 2. Variation of constants.}
Take $T_0>D+1$, to be fixed below using only $v$ and $D$, and suppose
$T\ge T_0$. For $T_0\le t\le T$, variation of constants gives
\[
 Y(t)=P(T_0,t)Y(T_0)
       +\int_{T_0}^t P(s,t)\mathcal E_{q,T}(s)\,ds.
\]
Taking absolute values, integrating in $t$, and exchanging the order
of integration on $T_0\le s\le t\le T$ gives
\begin{align*}
 \int_{T_0}^T |Y(t)|\,dt
 &\le |Y(T_0)|\int_{T_0}^T P(T_0,t)\,dt
     +\int_{T_0}^T |\mathcal E_{q,T}(s)|
                    \left(\int_s^T P(s,t)\,dt\right)ds\\
 &\le (T_0+D)|Y(T_0)|+\int_{T_0}^T(s+D)|\mathcal E_{q,T}(s)|\,ds
\end{align*}
where we used \eqref{e.homogeneous} to bound the inner integral.

Note that   $(T_0+D)|Y(T_0)|$ is bounded.  Now \eqref{e.Y} can be bounded as 
\begin{equation}\label{dist:log-reduction}
 \left|\log\frac{S_v(T)}{S_w(\ell)}\right|
 \le M_0+\int_{T_0}^T(s+D)|\mathcal E_{q,T}(s)|\,ds
\end{equation}
for some $M_0=M_0(v,D,T_0)>0$. It remains to control the integral concerning the curvature difference $\mathcal E_{q,T}(s) = K(y(s))-K(x(s)) $. We first estimate $d(x(s),y(s))$.

\smallskip\noindent
\emph{Step 3. Exponential contraction between the two segments.}
Let $\xi=v^+$, and let $\sigma_q$ be the complete geodesic from $q$
toward $\xi$. Figure~\ref{fig:three-rays2} shows $\sigma_q$ together
with the two segments ending at $z$.

The preceding contraction lemma applies to
$\gamma$ and $\sigma_q$. As before, write $\delta_q=b_\xi(q)-b_\xi(p)$. Lemma \ref{lem:sync} gives
constants $C_0,\beta>0$ depending only on $v,D$ such that
\begin{equation*}\label{dist:infinite}
 d\bigl(\gamma(t),\sigma_q(t+\delta_q)\bigr)\le
 C_0e^{-\beta t}:=\varepsilon(t)  .
\end{equation*}
At time $T$, the point $\sigma_q(T+\delta_q)$ is therefore within
$\varepsilon(T)$ of $z$. Comparing the distances of these points from $q$ gives
\[
 |\Delta-\delta_q| = |\ell - T -\delta_q| 
 =\big|d(q,z)-d\bigl(q,\sigma_q(T+\delta_q)\bigr)\big|
 \le d\bigl(z,\sigma_q(T+\delta_q)\bigr)\le\varepsilon(T).
\]
We can now compare $\gamma_w$ with $\sigma_q$ at equal times. At time
$\ell=T+\Delta$,
\begin{align*}
 d\bigl(\gamma_w(\ell),\sigma_q(\ell)\bigr)
 & = d\bigl(z,\sigma_q(T+\Delta)\bigr)\\
 &\le d\bigl(z,\sigma_q(T+\delta_q)\bigr)
      +d\bigl(\sigma_q(T+\delta_q),\sigma_q(T+\Delta)\bigr)\\
 &\le\varepsilon(T)+|\Delta - \delta_q|\\
 &\le2\varepsilon(T).
\end{align*}
At time zero the distance is zero, since both geodesics start at $q$. By convexity
of distance between geodesics, for every $0\le r\le\ell$,
\[
 d\bigl(\gamma_w(r),\sigma_q(r)\bigr)
 \le\frac r\ell d\bigl(\gamma_w(\ell),\sigma_q(\ell)\bigr)
 \le2\varepsilon(T).
\]
For $D+1\le t\le T$ take $r=t+\Delta\in[0,\ell]$.
Then triangle inequality gives
\begin{align*}
 &d(x(t),y(t))\\ &\le d(x(t),\sigma_q(t+\delta_q)) + d(\sigma_q(t+\delta_q), \sigma_q(t+\Delta)) + d(\sigma_q(t+\Delta),y(t))\\
 &\le d\bigl(\gamma(t),\sigma_q(t+\delta_q)\bigr)
        +|\Delta - \delta_q|
        +d\bigl(\sigma_q(t+\Delta),\gamma_w(t+\Delta)\bigr)\notag\\
 &\le \varepsilon(t) + \varepsilon(T) + 2\varepsilon(T) \le 4\varepsilon(t) =  4C_0 e^{-\beta t}.\numberthis\label{geo:shadow}
\end{align*}

\smallskip\noindent
\emph{Step 4. Bounding the curvature difference.}
Recall that $h=\log(1+|K|)$ satisfies $|h(y)-h(x)|\le A d(x,y)^\alpha$
whenever $d(x,y)\le1$. Since $\gamma$ is forward good,
$h(\gamma(t))/t\to0$. Choose $T_0>D+1$ so large that for every $t\ge T_0$,
\[
 4C_0e^{-\beta t}\le1,\qquad h(\gamma(t))\le\tfrac12\alpha\beta t .
\]
For $T_0\le t\le T$ write $x=x(t)$ and $y=y(t)$ as before.
By \eqref{geo:shadow}, $|h(y)-h(x)|\le A d(x,y)^\alpha\le A$.
Using $K=1-e^h$ and $|e^u-1|\le e^{|u|}|u|$, we obtain
\begin{align*}
 |\mathcal E_{q,T}(t)|
 &=e^{h(x)}\big|e^{h(y)-h(x)}-1\big|\notag\\
 &\le A e^A e^{h(x)}d(x,y)^\alpha
 \le A e^A(4C_0)^\alpha e^{h(\gamma(t))-\alpha\beta t}
 \le C_1 e^{-\alpha\beta t/2},\label{dist:force}
\end{align*}
where $C_1=A e^A(4C_0)^\alpha$. Consequently,
\begin{equation}\label{dist:moment}
 \int_{T_0}^T (s+D)|\mathcal E_{q,T}(s)|\,ds
 \le C_1\int_{T_0}^\infty (s+D)e^{-\alpha\beta s/2}\,ds=:M_1<\infty .
\end{equation}
Both $T_0$ and $M_1$ depend only on $v,D$. Then \eqref{dist:log-reduction} and \eqref{dist:moment} give
\[
 e^{-(M_0+M_1)}\le\frac{S_w(\ell)}{S_v(T)}\le e^{M_0+M_1}
\]
uniformly in $T\ge T_0$ and $q\in\overline B(p,D)$. We conclude the proof of Lemma~\ref{lem:dist}.
\end{proof}

\section{Angular measure on the ideal boundary}\label{sec:visual}
In the next section we will establish a local product structure at area-almost every $p\in M$; this requires absolute continuity of the weak stable holonomy, which we will prove in Lemma \ref{lem:visual} below. 

At each point $p$, define the maps $E_p(v)=v^+$ for the endpoint of the geodesic ray from $p$ in direction $v$,
and $e_p=E_p^{-1}$. $E_p$ pushes forward the angular length $\lambda_p$ on $T_p^1M$ to {\em visual measure} $\nu_p=(E_p)_*\lambda_p$ on $\partial_\infty M$.

We fix $o\in M$ so that $\lambda_o$-almost every direction at $o$ is good in both time directions. This is possible due to Lemma \ref{l.4.2}. We further require  that $\lambda_o$-almost every direction at $o$ project into a prescribed $m$-conull set in $T^1S$. We will need this choice in Section~\ref{sec:hopf-expanded}.

Now consider a transversal to the weak stable foliation at $p$.
The key observation is that moving from $p$ to $o$ along the weak stable foliation of $v$ is the same as replacing $v$ by $F(v)=e_o(E_p(v))$. 
In this case, we need to show that the visual measures satisfy $\nu_o\ll\nu_p$ for every $p$, and that $\nu_p\sim\nu_o$ whenever almost every direction at $p$ is forward good.
This is proven by replace the ideal endpoint $v^+$ by a
finite point $z_T \in \gamma_v$. An angular increment at $p$ moves $z_T$ by a radial Jacobi field. Viewing that same increment from $o$ introduces a
second radial Jacobi field. Their quotient is precisely the one controlled
by Lemma~\ref{lem:dist}, independent of $T$. Then sending $T$ to infinity shows that the stable holonomy is absoltely continuous. 

\subsection{Changing the observer}\label{subsec:observer}\label{ss.5.1}
We start with a simple case where the transversal is $T^1_pM,$ i.e., where the base point $p$ is fixed.  
For $v\in  T_p^1M$ and $T>D=d(p,o)$, put
\[
 z_T=\gamma_v(T),\qquad \ell_T=d(o,z_T),\qquad
 F_T(v)=\overrightarrow{o z_T}.
\]
For $0\le t\le T$, compare the two segments at the fraction $t/T$ of
their respective lengths. By convexity of distance and $|\ell_T-T|\le D$,
\begin{align*}
 d\bigl(\gamma_v(t),\gamma_{F_T(v)}(t)\bigr)
 &\le d\bigl(\gamma_v(t),\gamma_{F_T(v)}(t\ell_T/T)\bigr)
      +\tfrac tT|\ell_T-T|\\
 &\le (1-t/T)D+(t/T)|\ell_T-T|\le D .
\end{align*}
Since the bound is uniform in $T$ and $v$, we see that if $v_n\to v$, $T_n\to\infty$ and $F_{T_n}(v_n)\to u$ along a
subsequence, then the rays of $u$ and $v$ stay a bounded distance apart, and therefore $u=e_o(E_p(v))$. Since $T_o^1M$ is compact and $v\mapsto e_o(E_p(v))$ is
continuous, this shows that $F_T\to F = e_o\circ E_p$ uniformly on compact subsets of $T^1M$.

\smallskip\noindent\emph{Passing to the limit.}
Let $G_p\subset T^1_pM$ denote the forward good directions at $p$. Given
$B\subset G_p$ whose image under $F$ has zero angular length, we hope
to prove $\lambda_p(B)=0$. It will suffice to show that the finite angular
maps $F_n$ at integer times are eventually monotone in local angular coordinates and that
$\liminf_n F_n'(v)>0$ at each $v\in G_p$. 
We explain this argument below. 

Let $F_n$ be monotone $C^1$ maps on a compact
interval, converging uniformly to a strictly monotone continuous $F$.
Write $g=\liminf_n|F_n'|$. On each subinterval $[a,b]$, Fatou's lemma gives
\[
 \int_a^b g(r)\,dr\le\liminf_n\int_a^b|F_n'(r)|\,dr
 =\lim_n |F_n(b)-F_n(a)|=|F(b)-F(a)|.
\]
Since $F$ is a homeomorphism onto its image, $B\mapsto |F(B)|$ is a
finite Borel measure, where $|\cdot|$ denotes length. Outer regularity
of this measure gives
\begin{equation}\label{eq:visual-fatou}
 \int_B \liminf_n|F_n'(r)|\,dr\le |F(B)|.
\end{equation}

\smallskip\noindent\emph{The angular derivative.}
Fix an orientation of $M$ and let $e^\perp$ be the positive unit normal
to a unit vector $e$. We use the following calculation twice. Suppose a
target $z(s)$ is seen from $o$ at distance $\ell(s)>0$ and angle
$\vartheta(s)$. Write $u(s)=\overrightarrow{o z(s)}$ and
$e_o=\dot\gamma_{u(s)}(\ell(s))$. Differentiating
$z(s)=\exp_o(\ell(s)u(s))$ in the radial and angular variables gives
\[
 z'(s)=\ell'(s)e_o+\vartheta'(s)S_{u(s)}(\ell(s))e_o^\perp,
 \,\,\, \mbox{ where }\,
 \vartheta'(s)=\frac{\langle z'(s),e_o^\perp\rangle}{S_{u(s)}(\ell(s))}.
\]
Indeed, varying the angle at unit speed with the radius fixed gives
the normal Jacobi field with scalar initial data $(0,1)$.

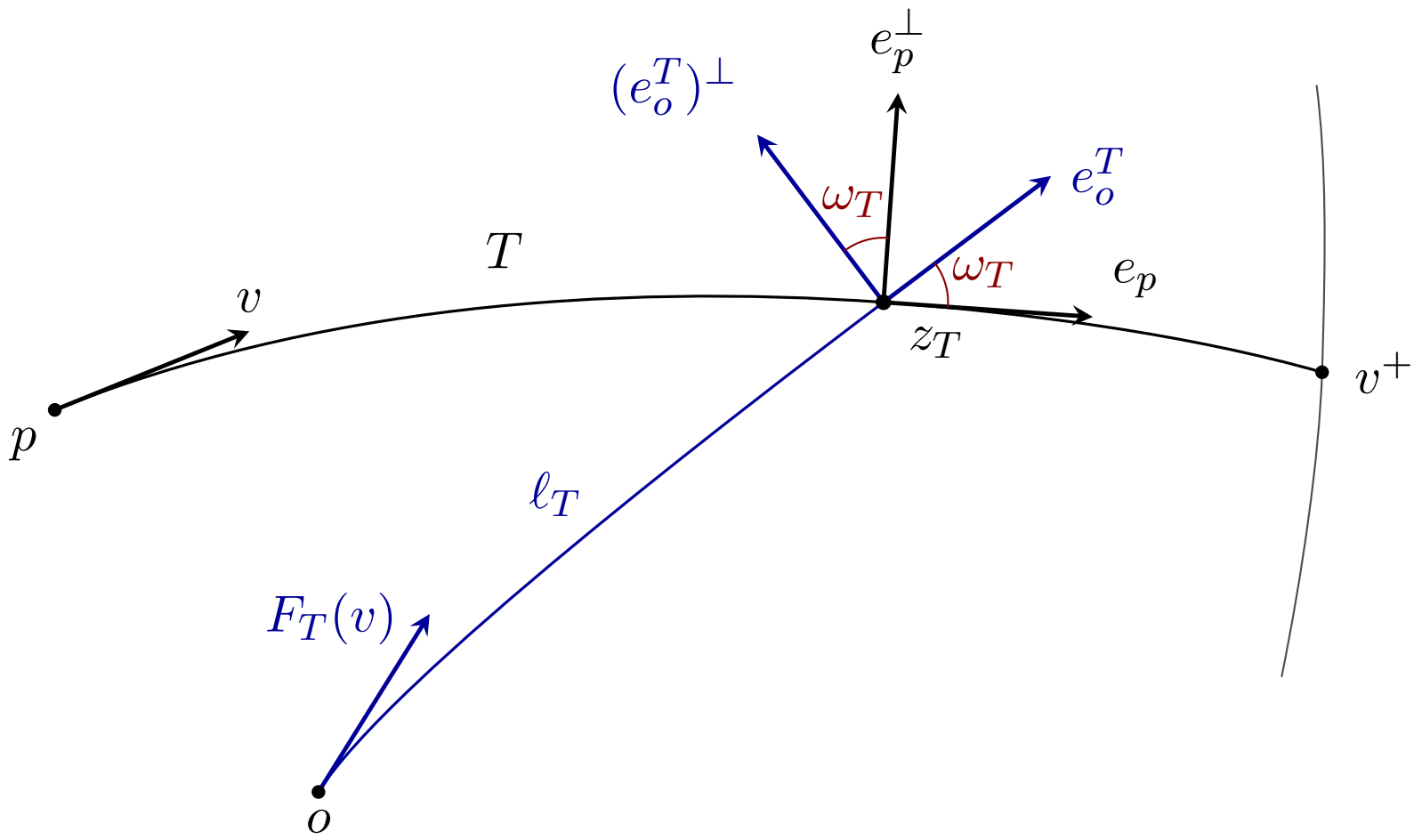
\begin{figure}[htbp]
  \centering
  \begin{tikzpicture}[>=stealth, line cap=round, line join=round,
  ray/.style={semithick},
  obs/.style={blue!60!black},
  vec/.style={->,line width=.9pt},
  ang/.style={red!55!black}]

  \coordinate (p)  at (0,4.22);
  \coordinate (o)  at (1.96,1.38);
  \coordinate (z)  at (6.16,5.02);
  \coordinate (xi) at (9.42,4.50);
  \def\vectorLength{1.56cm} 
  \def\pDir{-4}    
  \def\oDir{37}    

  \draw[black!70] (9.12,2.24)
    .. controls (9.27,2.98) and (9.40,3.87) .. (xi)
    .. controls (9.45,5.44) and (9.45,6.07) .. (9.38,6.63);
  \draw[ray] (p) .. controls +(22:2.05) and +({\pDir+180}:2.05) ..
    node[pos=.55,above=4pt] {$T$} (z)
    .. controls +(\pDir:1.05) and +(164:1.00) .. (xi);

  \draw[ray,obs] (o) .. controls +(58:.98) and +({\oDir+180}:1.35) ..
    node[pos=.55,above left=2pt,yshift=-5pt] {$\ell_T$} (z);
  \draw[vec] (p) -- ++(22:\vectorLength) node[above] {$v$};
  \draw[vec,obs] (o) -- ++(58:\vectorLength) node[pos=.88,above left,yshift=-6pt] {$F_T(v)$};

  \begin{scope}[shift={(z)}]
    \draw[vec] (0,0) -- (\pDir:\vectorLength) node[above right] {$e_p$};
    \draw[vec,obs] (0,0) -- (\oDir:\vectorLength) node[right] {$e_o^T$};
    \draw[vec] (0,0) -- ({\pDir+90}:\vectorLength) node[above] {$e_p^\perp$};
    \draw[vec,obs] (0,0) -- ({\oDir+90}:\vectorLength)
      node[above left] {$(e_o^T)^\perp$};
    \foreach \turn in {0,90}{
      \draw[ang] ({\pDir+\turn}:.48)
        arc[start angle={\pDir+\turn},end angle={\oDir+\turn},radius=.48];
      \node[ang] at ({(\pDir+\oDir)/2+\turn}:.78) {$\omega_T$};
    }
  \end{scope}

  \fill (p)  circle (1.45pt) node[below left] {$p$};
  \fill (o)  circle (1.45pt) node[below] {$o$};
  \fill (z)  circle (1.65pt) node[below right=2pt] {$z_T$};
  \fill (xi) circle (1.45pt) node[right=3pt] {$v^+$};
\end{tikzpicture}
 \caption{The segments from $p$ and $o$ reach $z_T$ with terminal
  velocities $e_p$ and $e_o^T$. Their positive normals also form
  the angle $\omega_T$, giving
  $\langle e_p^\perp,(e_o^T)^\perp\rangle=\cos\omega_T$.}
  \label{f.5.1}
\end{figure}

Now rotate $v$ at $p$ with unit angular speed, using the positive angle
$\theta$ as parameter and measuring $F_T$ in positive angles at $o$. At $z_T$ write
$e_p=\dot\gamma_v(T)$ and $e_o^T=\dot\gamma_{F_T(v)}(\ell_T)$, and let
$\omega_T$ be the angle between them. The target velocity is
$S_v(T)e_p^\perp$. Its projection onto $(e_o^T)^\perp$ therefore gives
\begin{equation}\label{eq:fiber-angle}
 F_T'(\theta)=\frac{S_v(T)}{S_{F_T(v)}(\ell_T)}\cos\omega_T .
\end{equation}
See Figure \ref{f.5.1}.

To apply distortion we must also bound the loss from this projection, namely $\cos \omega_T$, uniformly in $v$ and $T$.
In polar coordinates based at $z_T$, the angular coefficient of the metric
is $S_u(r)^2\ge r^2$ by \eqref{geo:radial-lower}. Thus
$\exp_{z_T}^{-1}$ is $1$-Lipschitz. Its values at $p$ and $o$ are
$-Te_p$ and $-\ell_T e_o^T$, so
\[
 D^2\ge |Te_p-\ell_T e_o^T|^2
      =(T-\ell_T)^2+2T\ell_T(1-\cos\omega_T).
\]
In particular,
\begin{equation}\label{vis:terminal-angle}
 0\le 1-\cos\omega_T\le\frac{D^2}{2T(T-D)} .
\end{equation}
For large $T$ this gives $\cos\omega_T\ge1/2$ for all directions at $p$. In particular, $F_n$ is increasing for all $n$ sufficiently large. 
For each forward good $v$, Lemma~\ref{lem:dist} now gives the required lower bound
\begin{equation}\label{e.F_T}
\liminf_{T\to\infty} F_T'(v)\ge 1/(2C(v,D))>0.
\end{equation}

The map $F=e_o\circ E_p$ is
a homeomorphism of circles. On each sufficiently small closed angular arc,
uniform convergence puts $F$ and all large $F_n$ in a common angular
chart. If $\nu_o(N)=0$ for a Borel set $N\in \partial_\infty M$, put
$B=G_p\cap E_p^{-1}(N)$. Applying \eqref{eq:visual-fatou} on angular arcs and partitioning the
circle into finitely many such arcs gives
\[
 \int_B \liminf_n F_n'(v)\,d\lambda_p(v)
 \le \lambda_o(F(B))\le\lambda_o(e_o(N))=0 .
\]
The integrand is positive on $B$, so $\lambda_p(B)=0$; therefore
$(E_p)_*(\lambda_p|_{G_p})\ll\nu_o$. 

The argument above used goodness at
the starting fiber $T^1_pM$. Reversing the role by taking $o$ as the starting fiber gives $\nu_o\ll\nu_p$
for every $p$, since $G_o$ has full angular measure. Furthermore, if $G_p$ also
has full angular measure, then the two visual measures are equivalent.

\subsection{Projection of a moving transversal}

We now consider a general transveral to the weak stable foliation; in particular, both the basepoint $x(s)$ and the direction
$v(s)$ are allowed to move. 
In this case, even if the target $z_T$ stays fixed, the direction from $x(s)$ to that target can rotate. 

\begin{lemma}[Visual projection of a general transversal]\label{lem:visual}
Fix $o\in M$ so that $\lambda_o$-almost every direction at $o$ is forward good. Let $w:I\to T^1M$ be a $C^1$ immersed arc transverse to the weak stable
foliation and put $H(s)=w(s)^+$. After restricting $I$ to a compact interval
about any interior parameter, $H$ is a homeomorphism onto its image. Let
$G=\{s\in I:w(s)\text{ is forward good}\}$. Then one has 
\begin{align}
 H_*(\mathbf 1_G\,ds)&\ll\nu_o,\label{eq:visual-forward}\\
 \nu_o|_{H(I)}&\ll H_*(ds).\label{eq:visual-reverse}
\end{align}
Consequently, 
if $G$ has full length in $I$, then $H_*(ds)\sim\nu_o|_{H(I)}$.
\end{lemma}

\begin{proof}
Write $w(s)=(x(s),v(s))$, $\gamma_s=\gamma_{w(s)}$, and put
\[
 z_T(s)=\gamma_s(T),\,\, \ell_T(s)=d(o,z_T(s)),\,\,
 F_T(s)=\overrightarrow{o z_T(s)},\,\, F(s)=e_o(H(s)).
\]
Work on a compact interval $I$ about the parameter in question and put
$D=\sup_I d(o,x(s))$. By the argument in Section \ref{ss.5.1}, $F_T\to F$ uniformly.
Shrink $I$ so that $F(I)$ and all sufficiently large $F_T(I)$ lie in
one angular chart at $o$. We will use \eqref{eq:visual-fatou} first for
$F_n$ and then for its inverse. For this purpose we need to control $F_T'$ from both sides.

\smallskip\noindent\emph{Rotation changes the target.}
Fix $s$ and let
$N(t)=\dot\gamma_s(t)^\perp$ be the parallel unit normal. In the notation
of \eqref{pre:jacobi-ode}, the initial variation has components
\[
 a=\langle x'(s),v(s)\rangle,\qquad
 j_0=\langle x'(s),N(0)\rangle,\qquad
 j_1=\langle D_s v(s),N(0)\rangle .
\]
Here $j_1$ is the angular velocity of $v(s)$ measured by parallel
transport along $x$. Fix the target at $z=z_T(s)$ and define
$\widehat v(r)=\overrightarrow{x(r)z}$ for $r$ near $s$. At $r=s$,
$\widehat v(s)=v(s)$. To compare the two angular velocities, let
$\widehat\gamma_r(t)=\exp_{x(r)}(t\widehat v(r))$,
$L(r)=d(x(r),z)$, and
$Y(t)=\partial_r\widehat\gamma_r(t)|_{r=s}$. In particular, we have 
$$
\hat\gamma_r(L(r)) = z.
$$
Differentiating the two
endpoint conditions gives
\[
 Y(0)=x'(s),\qquad
 0=\left.\frac d{dr}\widehat\gamma_r(L(r))\right|_{r=s}
   =Y(T)+L'(s)\dot\gamma_s(T).
\]
Note that the last term is tangent to $\gamma_s$. Thus the normal component
$y(t)=\langle Y(t),N(t)\rangle$ is a scalar Jacobi field with
$y(0)=j_0$ and $y(T)=0$. By the defining boundary conditions of $j_{w(s),T}$ in Section \ref{sec:prelim}, 
we have $y(t)=j_0j_{w(s),T}(t)$. In particular the angular velocity needed to keep
aiming at $z$ is
\begin{equation}\label{e.hatv}
 \langle D_r\widehat v(r)|_{r=s},N(0)\rangle
 =\langle D_tY(0),N(0)\rangle=y'(0)=j_0u_T^s(w(s)).
\end{equation}
Here the first equality uses $D_r\partial_t\widehat\gamma_r
=D_t\partial_r\widehat\gamma_r$ at $t=0$. To see the subtraction at a common basepoint,
let $P_{r,s}$ transport vectors from $x(r)$ back to $x(s)$ along $x$. See Figure \ref{f.fixed_target}.
The two unit vectors agree at $s$, and their derivatives are normal to
$v(s)$, so \eqref{e.hatv} gives
\[
 P_{r,s}v(r)-P_{r,s}\widehat v(r)
 =(r-s)\underbrace{\big(j_1-j_0u_T^s(w(s))\big)}_{\displaystyle\chi_T(s)}
 N(0)+o(|r-s|).
\]
Parallel transport preserves angles. Thus at $x(r)$ the signed angle
from $\widehat v(r)$ to $v(r)$ is also $(r-s)\chi_T(s)+o(|r-s|)$.

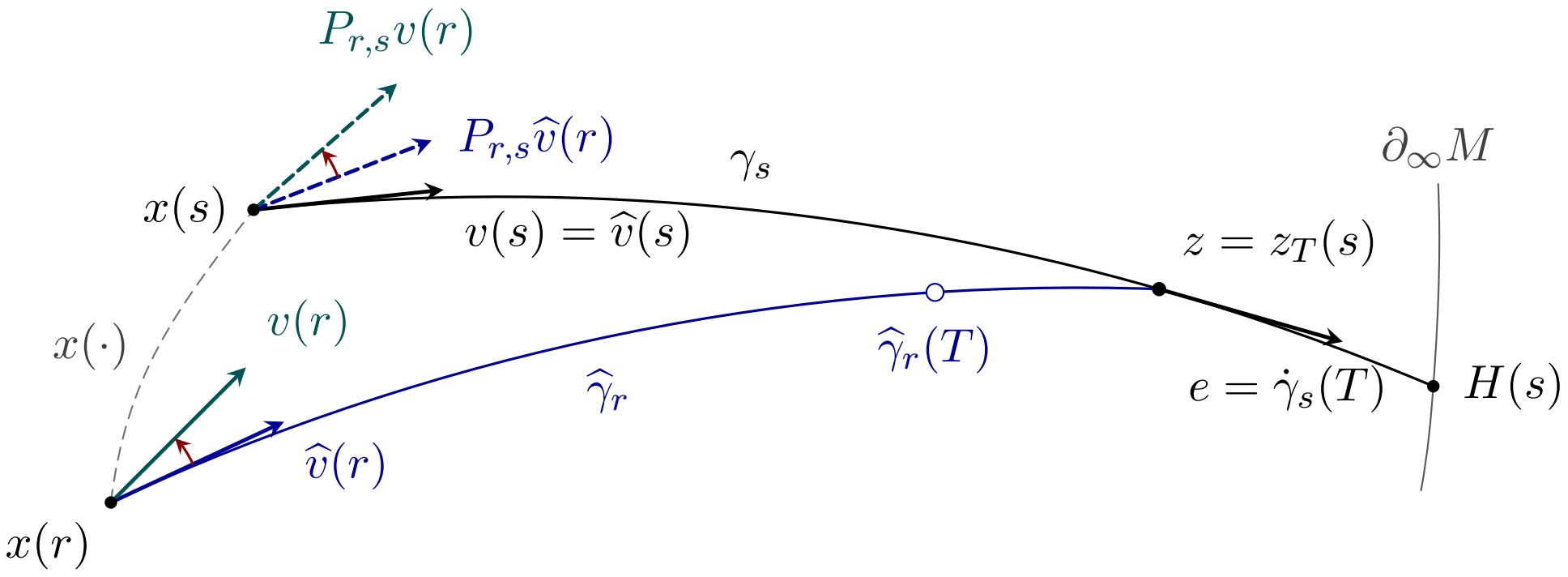
\begin{figure}[htbp]
\centering
\begin{tikzpicture}[>=stealth, line cap=round, line join=round,
  ray/.style={semithick}, fixed/.style={blue!60!black},
  moving/.style={teal!66!black}, vec/.style={->,line width=.9pt},
  transported/.style={vec,dash pattern=on 3pt off 1.6pt},
  angle mark/.style={red!55!black,semithick,->}]
  \def\vectorLength{1.56cm}
  \def\refRadius{19.4536cm}
  \def\fixedRadius{18.7114cm}
  \def\aimAngle{25}
  \def\givenAngle{45}
  \def\transportTurn{-3.7} 
  \coordinate (z) at (8.6,2.2);

  \draw[ray] (z) arc (74:96:\refRadius) coordinate (xs);
  \draw[ray] (z) arc (74:67:\refRadius) coordinate (Hs);
  \draw[ray,fixed] (z) arc (88:115:\fixedRadius) coordinate (xr);
  \path (z) arc (74:84:\refRadius) node[above=3pt] {$\gamma_s$};
  \path (z) arc (88:103:\fixedRadius)
    node[below right=2pt,fixed] {$\widehat\gamma_r$};
  \begin{scope}[shift={(Hs)}]
    \draw[black!65] (-.10,-.85) .. controls (-.04,-.52) and (-.02,-.27)
      .. (0,0) .. controls (.05,.67) and (.06,1.20) .. (.04,1.65)
      node[above,text=black!75] {$\partial_\infty M$};
  \end{scope}
  \draw[black!55,densely dashed] (xr) to[out=83,in=-128]
    node[pos=.50,left=3pt,text=black!75] {$x(\cdot)$} (xs);

  \begin{scope}[shift={(xr)}]
    \draw[vec,fixed] (0,0) -- (\aimAngle:\vectorLength)
      node[below right=1pt] {$\widehat v(r)$};
    \draw[vec,moving] (0,0) -- (\givenAngle:\vectorLength)
      node[above right=1pt] {$v(r)$};
    \draw[angle mark] (\aimAngle:.74) arc (\aimAngle:\givenAngle:.74);
  \end{scope}

  \begin{scope}[shift={(xs)}]
    \draw[vec] (0,0) -- (6:\vectorLength)
      node[below right=1pt] {$v(s)=\widehat v(s)$};
    \draw[transported,fixed] (0,0) -- ({\aimAngle+\transportTurn}:\vectorLength)
      node[right=2pt] {$P_{r,s}\widehat v(r)$};
    \draw[transported,moving] (0,0) -- ({\givenAngle+\transportTurn}:\vectorLength)
      node[above=2pt] {$P_{r,s}v(r)$};
    \draw[angle mark] ({\aimAngle+\transportTurn}:.74)
      arc[start angle={\aimAngle+\transportTurn},
          end angle={\givenAngle+\transportTurn},radius=.74];
  \end{scope}

  \path (z) arc (88:93.608:\fixedRadius) coordinate (timeT);
  \draw[fixed,fill=white] (timeT) circle (2pt)
    node[below=4pt] {$\widehat\gamma_r(T)$};
  \draw[vec] (z) -- ++(-16:\vectorLength)
    node[pos=.7,below=5pt] {$e = \dot\gamma_s(T)$};
  \fill (xs) circle (1.45pt) node[left=2pt] {$x(s)$};
  \fill (xr) circle (1.45pt) node[below left=1pt] {$x(r)$};
  \fill (z)  circle (1.65pt) node[above right=2pt] {$z=z_T(s)$};
  \fill (Hs) circle (1.45pt) node[right=3pt] {$H(s)$};
\end{tikzpicture}
\caption{The fixed target is $z=\gamma_s(T)=\widehat\gamma_r(L(r))$.
The open circle marks $\widehat\gamma_r(T)$ in the case $T<L(r)$.
The dashed vectors are the parallel transports along $x$ back to $x(s)$.
The two red arcs mark the same signed angle, whose derivative at $r=s$
is $\chi_T(s)=j_1-u_T^s(w(s))j_0$.}
\label{f.fixed_target}
\end{figure}

For the moving target, let $J(t)=\partial_r\gamma_r(t)|_{r=s}$. For each \(r\), the two geodesics \(\gamma_r\) and \(\widehat\gamma_r\) start at the same point \(x(r)\). Thus $J-Y$ cancels the motion of the basepoint; the remaining initial variation has signed angular velocity \(\chi_T(s)\). This shows that the normal component of $J-Y$ is $S_{w(s)}(t)\chi_T(s)$. At time $T$, $y(T)=0$, so this is also the
normal component of $z_T'(s)=J(T)$. Its tangential component is $a=\langle x'(s),v(s)\rangle$,
since $\partial_t\langle J,\dot\gamma_s\rangle
=\tfrac12\partial_r|\dot\gamma_r|^2|_{r=s}=0$. To summarize,
\begin{equation}\label{eq:visual-jacobi}
 z_T'(s)=a\,\dot\gamma_s(T)+S_{w(s)}(T)\chi_T(s)N(T).
\end{equation}
See Figure \ref{f.moving_target}.

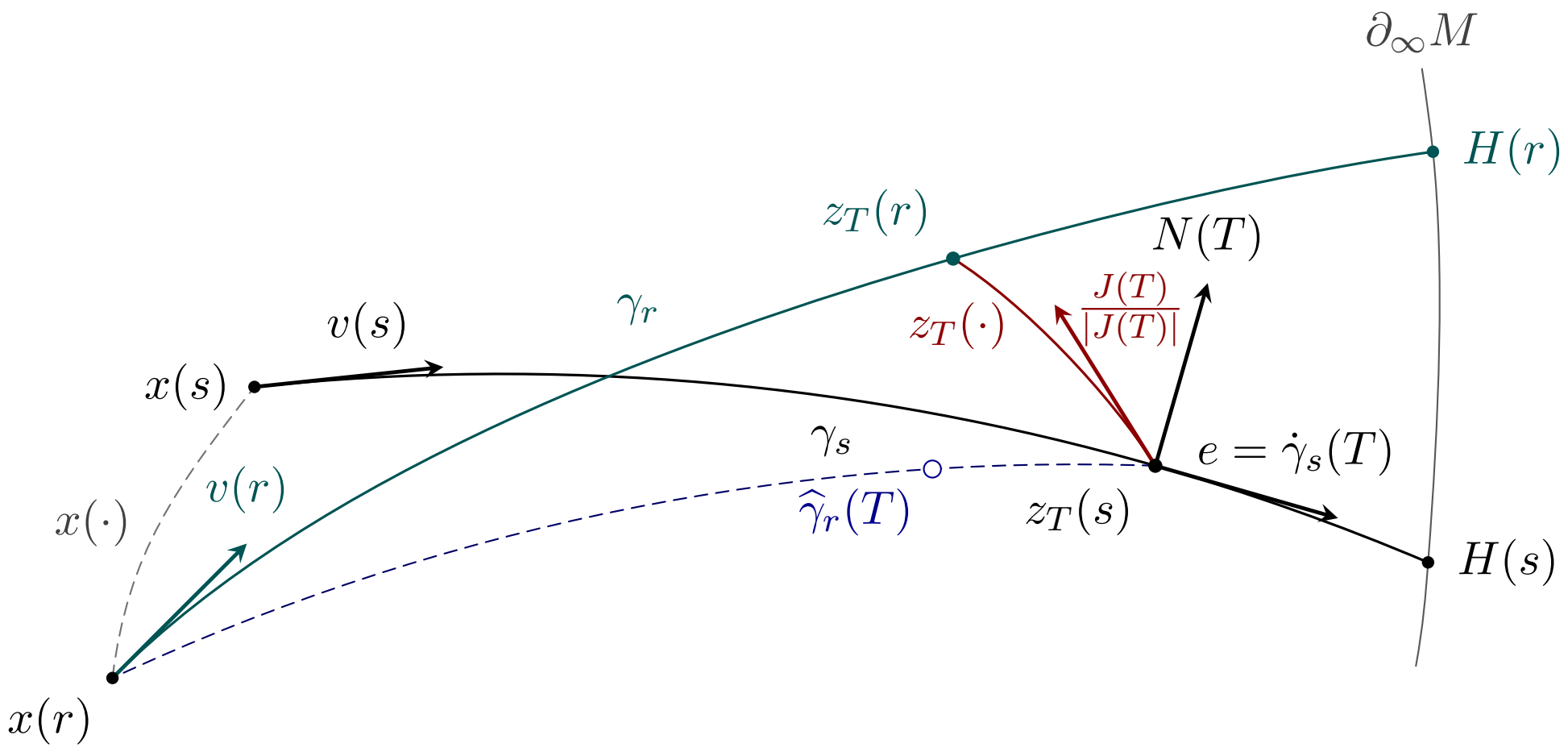
\begin{figure}[htbp]
\centering
\begin{tikzpicture}[>=stealth, line cap=round, line join=round,
  ray/.style={semithick}, moving/.style={teal!66!black},
  locus/.style={red!55!black,semithick},
  vec/.style={->,line width=.9pt}]
  \def\vectorLength{1.56cm}
  \def\refRadius{19.4536cm}
  \def\fixedRadius{18.7114cm}
  \coordinate (zs) at (8.6,2.2);

  \draw[ray] (zs) arc (74:96:\refRadius) coordinate (xs);
  \draw[ray] (zs) arc (74:67:\refRadius) coordinate (Hs);
  \draw[blue!40!black,densely dashed] (zs) arc (88:115:\fixedRadius)
    coordinate (xr);
  \path (zs) arc (88:93.608:\fixedRadius) coordinate (timeT);
  \draw[blue!55!black,fill=white] (timeT) circle (2pt)
    node[below left=1pt] {$\widehat\gamma_r(T)$};
  \draw[black!55,densely dashed] (xr) to[out=83,in=-128]
    node[pos=.50,left=3pt,text=black!75] {$x(\cdot)$} (xs);

  \path (zs) ++(-1.66,1.70) coordinate (zr);
  \path (Hs) ++(.04,3.37) coordinate (Hr);
  \draw[ray,moving] (xr) .. controls +(45:2.35) and +(196:2.45) ..
    node[pos=.70,above left=2pt] {$\gamma_r$} (zr)
    .. controls +(16:1.30) and +(188:1.27) .. (Hr);

  \begin{scope}[shift={(Hs)}]
    \draw[black!65] (-.10,-.85) .. controls (-.04,-.52) and (-.02,-.27)
      .. (0,0) .. controls (.09,1.18) and (.14,2.41) .. (.04,3.37)
      .. controls (.01,3.64) and (-.02,3.85) .. (-.05,4.05)
      node[above,text=black!75] {$\partial_\infty M$};
  \end{scope}

  \draw[locus] (zs) .. controls +(122:.69) and +(-32:.68) .. (zr)
    node[pos=.62,left=3pt] {$z_T(\cdot)$};

  \draw[vec] (xs) -- ++(6:\vectorLength)
    node[pos=.60,above=2pt] {$v(s)$};
  \draw[vec,moving] (xr) -- ++(45:\vectorLength)
    node[above=3pt] {$v(r)$};
  \draw[vec] (zs) -- ++(-16:\vectorLength)
    node[pos=.77,above=3pt] {$e = \dot\gamma_s(T)$};
  \draw[vec] (zs) -- ++(74:\vectorLength) node[above=1pt] {$N(T)$};
  \draw[vec,red!55!black] (zs) -- ++(122:\vectorLength)
    node[right=1pt,yshift=-1pt] {$\frac{J(T)}{|J(T)|}$};

  \path (zs) arc (74:82:\refRadius) node[below=3pt] {$\gamma_s$};
  \fill (xs) circle (1.45pt) node[left=2pt] {$x(s)$};
  \fill (xr) circle (1.45pt) node[below left=1pt] {$x(r)$};
  \fill (zs) circle (1.65pt) node[below left=2pt] {$z_T(s)$};
  \fill[moving] (zr) circle (1.65pt) node[above left=2pt] {$z_T(r)$};
  \fill (Hs) circle (1.45pt) node[right=3pt] {$H(s)$};
  \fill[moving] (Hr) circle (1.45pt) node[right=3pt] {$H(r)$};
\end{tikzpicture}
\caption{At the common time $T$, the two geodesics reach $z_T(s)=\gamma_s(T)$
and $z_T(r)=\gamma_r(T)$. The derivative $J(T)=z_T'(s)$ is tangent to the
red curve at $z_T(s)$. The dashed blue segment keeps the target $z_T(s)$ fixed.
The normal component of $J(T)$ is $S_{w(s)}(T)\chi_T(s)$.}
\label{f.moving_target}
\end{figure}

\smallskip\noindent\emph{The observed angle and transversality.} 
We now convert the velocity \(z_T'(s)\) of the moving target obtained in \eqref{eq:visual-jacobi} into the angular velocity \(F_T'(s)\) seen from \(o\). Write \(e=\dot\gamma_s(T)\) and \(e_o^T=\dot\gamma_{F_T(s)}(\ell_T(s))\). As in Figure \ref{f.5.1}, a unit angular displacement at \(o\) produces a displacement of length \(S_{F_T(s)}(\ell_T(s))\) in the direction \((e_o^T)^\perp\). Thus
\[
 S_{F_T(s)}(\ell_T(s))F_T'(s)
 =\langle z_T'(s),(e_o^T)^\perp\rangle.
\]
Substituting \eqref{eq:visual-jacobi} and using \(\langle N(T),(e_o^T)^\perp\rangle=\cos\omega_T\), we obtain
\begin{equation}\label{e.FT'}
 F_T'(s)=
 \frac{S_{w(s)}(T)}{S_{F_T(s)}(\ell_T(s))}
 \underbrace{\left(
   \chi_T(s)\cos\omega_T+
   \frac{a}{S_{w(s)}(T)}\langle e,(e_o^T)^\perp\rangle
 \right)}_{R_T(s)}.
\end{equation}

The first factor can be controlled by Lemma \ref{lem:dist}. Below we show that, after orienting \(I\), the second factor is bounded above and away from zero uniformly in \(s\) for all sufficiently large \(T\).

Recall that \(\chi_T(s)\) was obtained by subtracting from \(j_1\) the angular velocity required to keep the finite target \(z_T(s)\) fixed. Consider the case where the ideal endpoint \(\xi=H(s)\) is fixed. As the basepoint moves along \(x(r)\), the direction toward \(\xi\) is \(v_\xi(x(r))=-\nabla b_\xi(x(r))\). By the Busemann Hessian formula, its angular velocity at \(r=s\) is
\[
 \left\langle D_r v_\xi(x(r))\big|_{r=s},N(0)\right\rangle
 =-\nabla^2 b_\xi(x'(s),N(0))
 =u^s(w(s))j_0.
\]
Since the weak stable leaf is the graph of \(v_\xi\), a variation with base velocity \(x'(s)\) is tangent to that leaf if and only if \(j_1=u^s(w(s))j_0\). Transversality therefore gives
\[
 \chi(s):=j_1-u^s(w(s))j_0\ne0.
\]
By continuity and compactness, we can orient \(I\) so that \(\chi\ge c>0\) on \(I\).

It remains to transfer the lower bound on $\chi$ to $R_T$. We start by writing
\begin{align*}
 R_T(s)&-\chi(s)\\
 =&\ \chi_T(s)\cos\omega_T-\chi(s)
   +\frac{a}{S_{w(s)}(T)}\langle e,(e_o^T)^\perp\rangle\\
 =&\ \bigl(\chi_T(s)-\chi(s)\bigr)\cos\omega_T
   +\chi(s)(\cos\omega_T-1)\\
   &+\frac{a}{S_{w(s)}(T)}\langle e,(e_o^T)^\perp\rangle\\
 =&\ I + II + III.  
\end{align*}

For $I$, recall that
$\chi_T(s)=j_1-u_T^s(w(s))j_0$ and $\chi(s)=j_1-u^s(w(s))j_0$. By \eqref{geo:green-limit} and the radial
bound $S_{w(s)}(r)\ge r$, we obtain
\begin{align*}
 |I|
 &\le |j_0|\bigl(u^s(w(s))-u_T^s(w(s))\bigr)\\
 &=|j_0|\int_T^\infty\frac{dr}{S_{w(s)}(r)^2}
 \le |j_0|\int_T^\infty\frac{dr}{r^2}
 =\frac{|j_0|}{T}.
\end{align*}

For $II$, apply
\eqref{vis:terminal-angle} to the segments from $x(s)$ and $o$ to
$z_T(s)$ 
to obtain 
\[
 |II|\le |\chi(s)(\cos\omega_T-1)|
 \le |\chi(s)|\,\frac{D^2}{2T(T-D)}.
\]
Finally, $III$ satisfies
\[
 |III|\le \left|\frac{a}{S_{w(s)}(T)}\langle e,(e_o^T)^\perp\rangle\right|
 \le \frac{|a|}{S_{w(s)}(T)}
 \le \frac{|a|}{T}.
\]

Collecting the estimates above, we obtain
\[
 \sup_{s\in I}|R_T(s)-\chi(s)|
 \le \frac{\sup_I|j_0|}{T}
     +\frac{D^2\sup_I|\chi|}{2T(T-D)}
     +\frac{\sup_I|a|}{T}
 \xrightarrow[T\to\infty]{}0.
\]

Hence \eqref{e.FT'} gives, for all sufficiently large \(T\), uniformly on $I$,
\begin{equation}\label{jac:angular}
 \frac c2\,\frac{S_{w(s)}(T)}{S_{F_T(s)}(\ell_T(s))}
 \le F_T'(s)\le
 (1+\sup_I\chi)\,\frac{S_{w(s)}(T)}{S_{F_T(s)}(\ell_T(s))}.  
\end{equation}
In particular \(F_T\) is increasing, so its uniform limit \(F\) is nondecreasing. If \(F\) were constant on a nondegenerate subinterval, all vectors \(w(s)\) there would have the same future endpoint and hence lie in the same weak stable leaf, contradicting transversality. Thus \(F\) is strictly increasing, and \(H=E_o\circ F\) is a homeomorphism onto its image.

\smallskip\noindent\emph{Absolute continuity.}
The proof of \eqref{eq:visual-forward} is similar to Section \ref{ss.5.1}. Fix $s\in G$. Apply
Lemma~\ref{lem:dist} with reference ray $\gamma_{w(s)}$, second basepoint
$o$, and terminal point $z_n(s)$. The lower bound in \eqref{jac:angular}
gives
\[
 \liminf_n F_n'(s)\ge \frac{c}{2C(w(s),D)}>0 .
\]
If $\nu_o(N)=0$, set $B=G\cap H^{-1}(N)$. Then
$F(B)\subset e_o(N)$ has zero angular length. By
\eqref{eq:visual-fatou}, the integral of the positive function $\liminf_n F_n'$ over $B$ is
zero, and hence $|B|=0$.

To prove \eqref{eq:visual-reverse}, we must show that $|B|=0$ implies
$|F(B)|=0$ for every Borel set $B\subset I$, including those where
$w(s)$ may not be forward good. Fix a compact interval
$J\subset\operatorname{int}F(I)$. By monotonicity and uniform convergence,
$J\subset F_n(I)$ for all sufficiently large $n$, and the inverse maps
$s_n=F_n^{-1}|_J$ converge uniformly on $J$ to $F^{-1}|_J$. Applying
\eqref{eq:visual-fatou} to these inverse maps gives
\[
 \int_{F(B)\cap J}\liminf_{n\to\infty}s_n'(\theta)\,d\theta
 \le |F^{-1}(F(B)\cap J)|
 = |B\cap F^{-1}(J)|\le |B|.
\]
It therefore suffices to prove that $\liminf_n s_n'(\theta)>0$ for
angular-almost every $\theta\in J$. This is where we use goodness at
the observer $o$.

Fix a forward good direction $\theta\in J$ and put $r_n=s_n(\theta)$.
The choice of $r_n$ ensures that the finite target $z_n(r_n)$ lies
on the ray from $o$ in direction $\theta$ for every sufficiently large
$n$. Indeed, writing $L_n=d(o,z_n(r_n))$, we have
\[
 F_n(r_n)=\theta,\qquad
 \gamma_\theta(L_n)=z_n(r_n)=\gamma_{w(r_n)}(n).
\]
Evaluating the upper bound in \eqref{jac:angular} at $r_n$ and taking
reciprocals gives
\[
 s_n'(\theta)=\frac{1}{F_n'(r_n)}
 \ge \frac{1}{C_I}\frac{S_\theta(L_n)}{S_{w(r_n)}(n)}.
\]
We can now apply Lemma~\ref{lem:dist} with $\theta$ as the reference
direction and $z_n(r_n)$ as the common terminal point. The second
basepoint $x(r_n)$ varies with $n$, but $d(o,x(r_n))\le D$ and
$|L_n-n|\le d(o,x(r_n))$, so $L_n\to\infty$. Uniformity in the second
basepoint gives
\[
 \frac{S_{w(r_n)}(n)}{S_\theta(L_n)}\le C(\theta,D)
 \quad\text{for all sufficiently large }n.
\]
Hence $\liminf_n s_n'(\theta)\ge 1/(C_I C(\theta,D))>0$.
The forward good directions at $o$ have full angular measure, so the
integrand in the Fatou inequality is positive almost everywhere on $J$.

If $|B|=0$, that inequality now gives $|F(B)\cap J|=0$. Exhausting
$\operatorname{int}F(I)$ by compact intervals and using that the two
endpoints have zero angular length, we obtain $\nu_o(H(B))=|F(B)|=0$.
\end{proof}

\section{The Hopf argument in endpoint coordinates}\label{sec:hopf-expanded}
Now we prove ergodicity of the Liouvile measure using the Hopf argument. The goal is to show, using Lemma \ref{lem:visual}, that almost every point in $M$ has a neighborhood in which $m$ has a local product structure. Then, Birkhoff theorem implies that any flow invariant function must be a constant within said box, and the connectedness of the regular set $\Reg$ (Lemma \ref{lem:regular-set-connected}) forces such functions to be constant almost everywhere.

Take a countable family $\mathcal F\subset C_c(X,\R)$ dense in $L^1(m)$.
By Birkhoff's theorem, Lemma~\ref{l.4.2} and time reversal, there is a
flow-invariant conull set $\Omega\subset X$ on which every vector is
good in both time directions and the forward and backward averages of
each $f\in\mathcal F$ converge to the same value $\bar f$. Put
$\widetilde\Omega=P^{-1}(\Omega)$ and choose $o$ as in Section~\ref{sec:visual}
with $\lambda_o(T_o^1M\setminus\widetilde\Omega)=0$.

Fix $f\in\mathcal F$. For $v,w\in\widetilde\Omega$ we have
\begin{equation}\label{hopf:birkhoff-equality}
 \bar f(Pv)=\bar f(Pw)
 \qquad\text{if}\qquad v^+=w^+\quad\text{or}\quad v^-=w^- .
\end{equation}
Indeed, if $v^+=w^+$, the two forward orbits are asymptotic after a
fixed time shift $\delta$ by Lemma~\ref{lem:sync}. Their forward limits
agree since $f$ is uniformly continuous and the shift changes the
average over $[0,T]$ by at most $2|\delta|\|f\|_\infty/T$. For a common
past endpoint we use the backward averages.

On a local section, the weak stable plaque of $v$ meets the weak
unstable plaque of $w$ at the point $[v,w]$ with endpoints $(v^+,w^-)$.
To apply \eqref{hopf:birkhoff-equality} twice, we need
$[v,w]\in\widetilde\Omega$ for almost every pair $(v,w)$. This is
where we use local product structure.

\begin{proposition}[Local product measure class]\label{prop:endpoint-product}
If $Pw_0\in\Reg$, there is a local section $\Sigma$ with an open
neighborhood $\Sigma_0$ of $w_0$ on which
\[
 \mathcal E:\Sigma_0\longrightarrow U^+\times U^-,
 \qquad w\longmapsto(w^+,w^-)
\]
is a homeomorphism onto a product of open boundary arcs. Moreover,
\begin{equation}\label{hopf:product}
 \mathcal E_*(\lambda_\Sigma|_{\Sigma_0})
 \sim (\nu_o|_{U^+})\otimes(\nu_o|_{U^-}).
\end{equation}
\end{proposition}

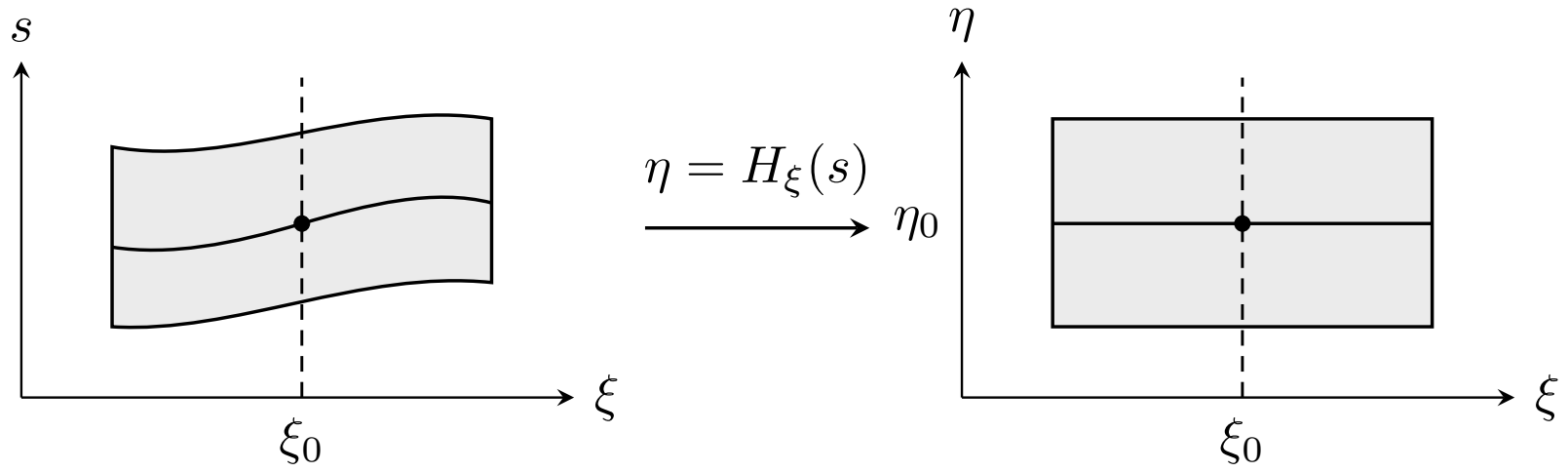
\begin{figure}[htbp]
\centering
\begin{tikzpicture}[x=1.12cm,y=1.00cm,>=stealth,
  axes/.style={->,line width=.45pt}, edge/.style={line width=.65pt},
  slice/.style={densely dashed,line width=.55pt},
  band/.style={fill=black!8,draw=none}, every node/.style={font=\small}]
  \path[band] (.55,.48) .. controls (1.3,.43) and (2.05,.87) .. (2.85,.78)
    -- (2.85,1.89) .. controls (2.05,2.03) and (1.3,1.55) .. (.55,1.70) -- cycle;
  \draw[edge] (.55,.48) .. controls (1.3,.43) and (2.05,.87) .. (2.85,.78)
    -- (2.85,1.89) .. controls (2.05,2.03) and (1.3,1.55) .. (.55,1.70) -- cycle;
  \draw[edge] (.55,1.02) .. controls (.9,.96) and (1.28,1.04) .. (1.7,1.18)
    .. controls (2.1,1.31) and (2.5,1.42) .. (2.85,1.32);
  \draw[slice] (1.7,0) -- (1.7,2.17);
  \fill (1.7,1.18) circle (1.6pt);
  \draw[axes] (0,0) -- (3.35,0) node[right] {$\xi$};
  \draw[axes] (0,0) -- (0,2.28) node[above] {$s$};
  \node[below] at (1.7,0) {$\xi_0$};
  \draw[->,line width=.65pt] (3.78,1.15) -- (5.14,1.15)
    node[midway,above=2pt] {$\eta=H_{\xi}(s)$};
  \begin{scope}[shift={(5.70,0)}]
    \path[band] (.55,.48) rectangle (2.85,1.89);
    \draw[edge] (.55,.48) rectangle (2.85,1.89);
    \draw[edge] (.55,1.18) -- (2.85,1.18);
    \draw[slice] (1.7,0) -- (1.7,2.17);
    \fill (1.7,1.18) circle (1.6pt);
    \draw[axes] (0,0) -- (3.35,0) node[right] {$\xi$};
    \draw[axes] (0,0) -- (0,2.28) node[above] {$\eta$};
    \node[below] at (1.7,0) {$\xi_0$};
    \node[left] at (0,1.18) {$\eta_0$};
  \end{scope}
\end{tikzpicture}
\caption{Along the weak stable plaque $\xi=\xi_0$ (dashed),
$H_{\xi_0}$ replaces $s$ by the past endpoint $\eta$.
The middle solid curve is the weak unstable plaque $\eta=\eta_0$.}
\label{fig:endpoint-rectangle}
\end{figure}

\begin{proof}
Take a section $\Sigma$ of vectors near $w_0$ based on a short unit-speed
arc $x(s)$ transverse to $w_0$, with flow box projecting injectively
into $\Reg$. In the base and angle coordinates $(s,\theta)$,
\eqref{pre:flow-box} gives $\lambda_\Sigma\sim ds\,d\theta$.
Since $m$ has the form $d\lambda_\Sigma\,dt$ in the box, invariance
of $\Omega$ implies that $\widetilde\Omega$ is conull on $\Sigma$.

\smallskip\noindent
\emph{Fix the basepoint.} Replace $\theta$ by $\xi=w^+$ to obtain local coordinates
\[
 w(s,\xi)=e_{x(s)}(\xi),\qquad (s,\xi)\in I\times J^+.
\]
By Fubini, $\widetilde\Omega$ has full angular measure on the fiber
arc over $x(s)$ for almost every $s$. For every $s>0$, each fiber $\{(s,\theta):\theta\in [0,2\pi)\}$ is transverse to the
weak stable foliation. Hence for such $s$, Lemma~\ref{lem:visual}
implies that $E_{x(s)}$ sends angular length on the arc to a measure
equivalent to $\nu_o|_{J^+}$. Thus $\lambda_\Sigma\sim ds\,d\nu_o(\xi)$.
Applying Fubini in the other order gives
\begin{equation}\label{eq:prop61-typical-slice}
 w(s,\xi)\in\widetilde\Omega\quad\text{for a.e. }s\in I,
 \qquad\text{for }\nu_o\text{-a.e. }\xi\in J^+.
\end{equation}

\smallskip\noindent
\emph{Fix the future endpoint.} Now we fix $\xi$ and put $H_\xi(s)=w(s,\xi)^-$. To apply
Lemma~\ref{lem:visual} to $s\mapsto-w(s,\xi)$ we check that the
$C^1$ weak stable plaque $s\mapsto w(s,\xi)$ is transverse to the
weak unstable foliation. By
\eqref{geo:busemann} its normal Jacobi data satisfy
$j_1=u^s(w)j_0$, where $j_0=\langle x'(s),w^\perp\rangle\ne0$.
Since $Pw\in\Reg$,
\[
 j_1-u^u(w)j_0=\big(u^s(w)-u^u(w)\big)j_0\ne0.
\]
Shrink $I\times J^+$ so that all past endpoints lie in one angular
chart. By Lemma~\ref{lem:visual}, each $H_\xi$ is locally strictly
monotone and hence strictly monotone on $I$. Thus
$(s,\xi)\mapsto(\xi,H_\xi(s))$ is continuous and injective, and its
image is open by invariance of domain. Take a rectangle $U^+\times U^-$
in the image about $(w_0^+,w_0^-)$ and let $\Sigma_0$ be its preimage
in the section. See Figure~\ref{fig:endpoint-rectangle}.

By \eqref{eq:prop61-typical-slice}, for $\nu_o$-almost every $\xi$
the vector $-w(s,\xi)$ is forward good for almost every $s$.
Applying Lemma~\ref{lem:visual} on $I_\xi=H_\xi^{-1}(U^-)$ gives
\begin{equation}\label{eq:prop61-past-slice}
 (H_\xi)_*(ds|_{I_\xi})\sim\nu_o|_{U^-}
 \qquad\text{for }\nu_o\text{-a.e. }\xi\in U^+.
\end{equation}
In both applications a countable cover of $\partial_\infty M$ allows us to from local compact
subintervals to open intervals. For a Borel set $B$ in the rectangle
with slices $B_\xi$, we obtain
\[
 \begin{aligned}
 \lambda_\Sigma(\mathcal E^{-1}B)=0
 &\iff |H_\xi^{-1}(B_\xi)|=0
            \quad\text{for }\nu_o\text{-a.e. }\xi\\
 &\iff \nu_o(B_\xi)=0\quad\text{for }\nu_o\text{-a.e. }\xi,
 \end{aligned}
\]
which proves \eqref{hopf:product} by Fubini.
\end{proof}

\begin{proof}[Proof of ergodicity in Theorem~\ref{th:general}]
Choose $v,w\in\Sigma_0$ independently with normalized transverse measure.
The law of $(v^+,w^-)$ is the product of the endpoint marginals, so
by \eqref{hopf:product} the law of $[v,w]=\mathcal E^{-1}(v^+,w^-)$
is equivalent to $\lambda_\Sigma|_{\Sigma_0}$. Thus for almost every
pair $(v,w)$ all three points belong to $\widetilde\Omega$, and
\eqref{hopf:birkhoff-equality} gives
\[
                 \bar f(Pv)=\bar f(P[v,w])=\bar f(Pw).
\]
By Fubini, $\bar f$ is a.e.\ constant on the projected section and
by flow invariance on the whole box.

Take a countable cover of $\Reg$ by such open boxes. Overlapping boxes
have the same constant since their intersection has positive measure.
As $\Reg$ is connected and conull by Lemma~\ref{lem:regular-set-connected}
and Assumption (2) of Theorem \ref{th:general}, $\bar f$ is constant $m$-almost everywhere.
The density of $\mathcal F$ in $L^1(m)$ gives ergodicity.
\end{proof}

\section{Examples}\label{sec:examples}
Throughout this section $\kappa=\sqrt{-K}$ and $h=\log(1+|K|)$.
Theorem \ref{th:general} yields ergodic geodesic flows on complete surfaces of finite area well beyond the setting of pinched negative curvature. Even on a surface with a single cusp, the curvature may tend to \(-\infty\) or to \(0\), the latter behavior occurring also on a cusp without rotational symmetry. On surfaces of infinite genus, we obtain ergodic flows for which the time-one derivative has infinite logarithmic moment and, along almost every orbit, expansion on the unstable Green line and contraction on the stable Green line are both superexponential. These dynamical properties can be realized with any prescribed \(\alpha\in(0,1)\) as the optimal uniform Hölder exponent of \(h=\log(1+|K|)\) at unit scale.

\subsection{Rotational cusps}
\label{ex:original-cusps}
We construct two complete negatively curved surfaces of finite area, one with a doubly exponential cusp and the other with a polynomial cusp. In both cases the cusp carries a rotational metric
\[
g=dr^2+a(r)^2\,d\theta^2,\qquad
r\geq0,\quad \theta\in\mathbb R/(2\pi\mathbb Z),
\]
where \(r\) is the distance from the entrance of the cusp and \(2\pi a(r)\) is the length of the corresponding circle. Writing \(b=-a'/a\), we have
\[
K=-\frac{a''}{a}=b'-b^2,\qquad
dA_g=a(r)\,dr\,d\theta.
\]

Let \(F\) be a smooth positive function on \([1,\infty)\) tending to zero at infinity; $F$ will be used to determine the shape of the cusp. We seek a metric for which \(a(r)\) is proportional to \(F(r+c)\) for all sufficiently large \(r\) and some constant \(c\). Put \(B=-F'/F\). Both choices of \(F\) below satisfy \(B>0\) and \(B^2>\max\{B',0\}\).

Now, start with a complete one-cusped hyperbolic surface of finite area and curvature \(-B(1)^2\), and truncate its cusp along a horocycle of length \(2\pi a_0\). Choose a smooth function \(\rho:[0,\infty)\to[1,\infty)\) such that
$\rho(r)=1$ near $r=0$, $0\leq\rho'\leq1$, and
$\rho'(r)=1$ for all sufficiently large $r$.
Set \(b(r)=B(\rho(r))\) and let \(a\) be the solution of
\[
a'(r)=-b(r)a(r),\qquad a(0)=a_0.
\]
Near \(r=0\) we have \(a(r)=a_0e^{-B(1)r}\), so the new metric agrees with the original hyperbolic metric near the gluing circle. For all sufficiently large \(r\), we have \(\rho(r)=r+c\) and hence
$
a'(r)/a(r)=F'(r+c)/F(r+c).
$
It follows that, on the tail,
\begin{equation}\label{ex:cusp-join}
a(r)=AF(x),\qquad x=r+c,\qquad A>0.
\end{equation}
Moreover, the curvature remains strictly negative throughout the new end, since
$K(r)=\rho'(r)B'(\rho(r))-B(\rho(r))^2<0.$
The resulting surface is complete and has finite area whenever \(\int_1^\infty F(x)\,dx<\infty\).

\smallskip\noindent
\emph{A doubly exponential cusp.}
Take $F(x)=e^{-e^x}$ with $x\ge 1$. Here $B=e^x$, so
\[
 K=e^x-e^{2x},\qquad
 \kappa=e^x\sqrt{1-e^{-x}},\qquad
 \frac{\kappa'}{\kappa}=1+\frac{1}{2(e^x-1)}.
\]
Therefore $K\to -\infty$ along the cusp. In particular $\kappa'\sim e^x$ but $(\log(1+\kappa))'$
is bounded. With $y=e^x$ the area and the curvature-root moment on
the tail are constant multiples of
\[
 \int_{y_0}^\infty e^{-y}\frac{dy}{y},\qquad
 \int_{y_0}^\infty e^{-y}\sqrt{1-y^{-1}}\,dy ,
\]
respectively. Thus $\kappa$ is integrable and fails to be globally
Lipschitz, whereas Corollary~\ref{cor:clean} applies.

\smallskip\noindent
\emph{A polynomial cusp.}
For $F(x)=x^{-2}$ and $B(x)=2/x$, construction~\eqref{ex:cusp-join}
produces a polynomial cusp with $$a=Ax^{-2}\quad \text{and}\quad K=-6x^{-2}$$ on its
tail.  Metrics of this warped-product form occur in the spectral theory
of generalized cusps \cite{HRS}. Here $F$ and $\kappa F$ are integrable,
$\kappa=\sqrt{6}/x$ has bounded gradient, and $K\to0$ from below. Thus Corollary~\ref{cor:clean} applies here as well.

\subsection{An angular perturbation of the polynomial cusp}
\label{ex:angular-cusp}
We now remove the rotational symmetry while keeping the curvature
bounds. Work beyond the compact transition of \eqref{ex:cusp-join}, where
$x=r+c$. Choose $x_0\ge3$ there and a smooth cutoff
$\zeta(x)$ which is zero near and below $x_0$ and one for $x\ge x_0+1$.
Change the profile to
\[
 a(x,\theta)=Ax^{-2}\big(1+\epsilon\zeta(x)x^{-8}\cos\theta\big).
\]
For $\epsilon>0$ sufficiently small, $a$ stays positive, and the compact
annulus on which $\zeta$ varies retains its strict negative curvature
by $C^2$ continuity. For the metric $dx^2+a(x,\theta)^2d\theta^2$ the
curvature is still $-a_{xx}/a$. Indeed the radial curves are unit-speed
geodesics and their angular variation $\partial_\theta$ is a perpendicular
Jacobi field of length $a$. Thus, where $\zeta=1$,
\begin{equation}\label{ex:angular-K}
 K=-\frac{6+110\epsilon x^{-8}\cos\theta}
           {x^2(1+\epsilon x^{-8}\cos\theta)} .
\end{equation}
This curvature is negative for all small $\epsilon$ and tends uniformly
to zero. Since $a\asymp x^{-2}$, the perturbed end has finite area and
is complete toward infinity.

Write $e_r=\partial_x$. The angular derivatives must be measured in the unit direction
$e_\theta=a^{-1}\partial_\theta$. From \eqref{ex:angular-K} we have
\begin{equation}\label{eq:derivativecurvature}
 \begin{aligned}
  K_x=12x^{-3}+O(\epsilon x^{-11}),\quad K_{xx}=O(x^{-4}),\\
 K_\theta,K_{\theta\theta}=O(\epsilon x^{-10}),\quad
 K_{x\theta}=O(\epsilon x^{-11}).  
\end{aligned}
 \end{equation}
In particular $|\nabla K|=O(x^{-3}+\epsilon x^{-8})$.
Since $\kappa\asymp x^{-1}$, the preceding estimate gives
\[
 |\nabla\kappa|
 =\frac{|\nabla K|}{2\kappa}
 =O(x^{-2}+\epsilon x^{-7}).
\]
Thus $\kappa$ has bounded gradient on the perturbed end. Together
with the compact transition region, this shows that
$\log(1+\kappa)$ is globally Lipschitz. Corollary~\ref{cor:clean}
therefore applies and the geodesic flow is ergodic.

Finally the perturbation destroys every Killing field on the end.
Suppose $Y=p(x,\theta)\partial_x+q(x,\theta)\partial_\theta$ generates a local
one-parameter family of isometries and is defined on the entire end.
The $xx$ and $x\theta$ components of the Killing equation give
$p_x=0$ (which implies $p=p(\theta)$) and $a^2q_x=-p_\theta$. The smooth periodic function
$p=p(\theta)$ has bounded derivative, so $q=O(x^5)$ on the tail by
integration of $a^{-2}=O(x^4)$. Since $Y$ preserves curvature,
\[
 pK_x+qK_\theta=0,\qquad
 K_\theta=\frac{104\epsilon x^{-10}\sin\theta}
                  {(1+\epsilon x^{-8}\cos\theta)^2}.
\]
Formula \eqref{eq:derivativecurvature} gives  $K_x=12x^{-3}+O(\epsilon x^{-11})$. Multiplying by $x^3$ and sending $x\to\infty$ gives $12p=0$.
Now $q_x=0$ and $qK_\theta=0$ force $q=0$ for $\sin\theta\ne0$,
and hence for every $\theta$. A Killing field is determined on a
connected domain by its value and covariant derivative at one point,
as its restrictions to geodesics are Jacobi fields. Therefore $Y$ vanishes
throughout the end.

\subsection{An infinite-genus surface with divergent derivative moment}\label{ex:infinite}
Eberlein constructed a finite-area surface of infinite topological type and unbounded negative curvature \cite{Eberlein1980}. In the next construction the area of a block of curvature $-n^2$ is comparable to $n^{-2}$. These blocks have summable areas, while their contributions to the curvature-root moment are comparable to $1/n$.

\begin{proposition}\label{prop:no-moment}
There is a complete smooth oriented finite-area surface $S$ with one end and infinite genus for which $K<0$, $|\nabla\kappa|\le1$, and
\[
 \int_S\kappa\,dA_g=\infty,\qquad
 \int_{T^1S}\log^+\|D\varphi^1_v\|\,dm(v)=\infty.
\]
The Liouville geodesic flow on $T^1S$ is ergodic.
\end{proposition}

\begin{proof}
Arrange genus-one blocks $B_n$ of curvature $-n^2$ in a one-sided chain, using a cylinder $C_n$ to join $B_n$ to $B_{n+1}$. The first block has only an outgoing boundary. Each subsequent block has one incoming and one outgoing boundary. Before trimming, all boundary circles are geodesics. The hyperbolic pair-of-pants construction realizes arbitrary positive boundary lengths \cite[Ch.~3]{Buser}.

Choose a smooth nondecreasing $\eta:[0,4]\to[0,1]$ equal to zero near $0$ and one near $4$, with $0\le\eta'\le1$. Take $C_n=[0,4]\times(\R/\mathbb Z)$ with metric
\[
 dt^2+\varepsilon_n^2 f_n(t)^2\,d\theta^2,\qquad
 f_n''=(n+\eta)^2 f_n,\qquad f_n(0)=1,\quad f_n'(0)=0.
\]
Then $f_n>0$ and $f_n'>0$ for $t>0$, since $f_n$ is strictly convex as long as $f_n>0$. The curvature root on $C_n$ is $n+\eta(t)$. Near $t=0$ the profile is $f_n(t)=\cosh(nt)$, which matches the outgoing geodesic boundary of $B_n$ of length $\varepsilon_n$.

At the other end put $a=n+1$. The identity
\[
 \big(a^2 f_n^2-(f_n')^2\big)'=2 f_n f_n'\big(a^2-(n+\eta)^2\big)\ge0
\]
gives $0<f_n'(4)<a f_n(4)$, since the expression in parentheses on the left has initial value $a^2$. Near $t=4$ the equation is $f_n''=a^2 f_n$. Thus $f_n(t)=b_n\cosh(a(d_n+t-4))$ there for some $b_n,d_n>0$. Indeed the coefficients of $e^{a(t-4)}$ and $e^{-a(t-4)}$ are $(f_n(4)\pm f_n'(4)/a)/2$, both positive. The incoming boundary of $B_{n+1}$ is chosen to have length $\varepsilon_n b_n$. At inward distance $r$ from that boundary its collar profile is $\varepsilon_n b_n\cosh(ar)$. Remove the part $0\le r<d_n$ and identify $r=d_n$ with $t=4$. The two expressions coincide near the seam in the coordinate $r=d_n+t-4$.

For each $n$, the numbers $b_n,d_n$ and the function $f_n$ were fixed before choosing $\varepsilon_n$. In curvature $-a^2$ the collar lemma gives disjoint half-collars about geodesic boundary circles, with guaranteed width $a^{-1}\operatorname{arsinh}(1/\sinh(aL/2))$ at a circle of length $L$ \cite[Thm.~4.1.1]{Buser}. This width tends to infinity as $L\to0$ for fixed $a$. Choose $\varepsilon_n>0$ so that the incoming collar has width greater than $d_n$ and
\[
 \underbrace{\varepsilon_n\int_0^4 f_n(t)\,dt}_{\text{area of }C_n}\le 2^{-n},
 \qquad
 \underbrace{\varepsilon_n b_n\int_0^{d_n}\cosh(ar)\,dr}_{\text{area removed from }B_{n+1}}\le (n+1)^{-2}.
\]
These choices determine all boundary lengths. Gluing the blocks and cylinders with compatible orientations gives a smooth surface without boundary. Every path escaping compact sets traverses infinitely many cylinders, each of length at least four between its two ends. Thus the surface is complete. The successive finite chains exhaust it, with connected complements and genera tending to infinity.

By Gauss--Bonnet the untrimmed area is $2\pi$ for $B_1$ and $4\pi/n^2$ for $B_n$, $n\ge2$. Write $B_n^{\rm ret}$ for the part retained after trimming. Then
\begin{equation}\label{ex:retained-area}
 \frac{4\pi-1}{n^2}\le\operatorname{Area}(B_n^{\rm ret})\le\frac{4\pi}{n^2}
 \qquad(n\ge2).
\end{equation}
The cylinder areas are summable, so the total area is finite. On $B_n^{\rm ret}$ we have $\kappa=n$, and \eqref{ex:retained-area} gives $\int_S\kappa\,dA_g\ge(4\pi-1)\sum_{n\ge2}1/n$. On $C_n$ we have $|\nabla\kappa|=|\eta'|\le1$. Consequently $\log(1+\kappa)$ is globally Lipschitz, and Corollary~\ref{cor:clean} applies.

To check the derivative moment, fix $v\in T^1S$ and put $b=\kappa(\pi v)-1\ge0$. The Lipschitz bound gives $\kappa(\gamma_v(t))\ge b$ for $0\le t\le1$. Apply $D\varphi^1_v$ to a unit horizontal variation normal to $v$. Its normal Jacobi field $j$ has initial data $(1,0)$, so $j$ stays positive and
\[
 j''-b^2 j=\big(\kappa(\gamma_v(t))^2-b^2\big)j\ge0 .
\]
The solution formula with these initial data gives $j(1)\ge\cosh b$ (the forcing has nonnegative kernel $\sinh(b(1-t))/b$, interpreted as $1-t$ when $b=0$). The Sasaki norm of the image is at least $j(1)$. Hence
\[
 \log^+\|D\varphi^1_v\|\ge \log\cosh b\ge \kappa(\pi v)-1-\log 2 .
\]
Integrating and using $\pi_*m=dA_g/A_S$ proves the second divergence.
\end{proof}
Together with the doubly exponential cusp in Section~\ref{ex:original-cusps}, Proposition~\ref{prop:no-moment} distinguishes two sufficient conditions. On the block surface $\kappa$ is Lipschitz and $\int_S\kappa\,dA_g=\infty$. On the doubly exponential cusp $\log(1+\kappa)$ is Lipschitz and $\int_S\kappa\,dA_g<\infty$, while $\kappa$ has unbounded derivative.

The topology matters for this example. On a complete finite-area surface of finite topological type with $K\le0$, Li's finite-total-curvature theorem \cite{Li} gives $\int_S|K|\,dA_g<\infty$. The Cauchy--Schwarz inequality then gives $\int_S\kappa\,dA_g<\infty$.

\subsection{A prescribed H\"older exponent and divergent derivative moment}\label{ex:exact-holder}
For each $0<\alpha<1$ the construction of Proposition~\ref{prop:no-moment} can be modified so that $h=\log(1+|K|)$ has uniform H\"older exponent $\alpha$ at unit scale, and its seminorm at every exponent $\beta\in(\alpha,1]$ is infinite. Both moment integrals in that proposition still diverge. Theorem~\ref{th:general} therefore gives an ergodic flow even though the Lipschitz condition of Corollary~\ref{cor:clean} fails.

Choose a smooth nondecreasing $\psi:\R\to[0,1]$ equal to zero on $(-\infty,-1]$ and one on $[1,\infty)$. For each $n$ put $w_n=\tfrac14 n^{-1/\alpha}$ and replace the curvature root on $C_n$ by
\[
 k_n(t)=n+\psi((t-2)/w_n).
\]
Use $f_n''=k_n^2f_n$ with the same initial conditions and choose the lengths $\varepsilon_n$ anew. The matching argument and \eqref{ex:retained-area} use only $n\le k_n\le n+1$ and its constant values near the two ends. The result is again smooth, complete, one-ended, and of finite area and infinite genus.

On $C_n$, $h=\log(1+k_n^2)$ changes by a quantity comparable to $1/n$ and $|\partial_t h|\le C/(nw_n)$. Its derivative is supported over $[2-w_n,2+w_n]$, at distance greater than one from either end of $C_n$. A minimizing segment of length $d\le1$ which meets this interval therefore lies entirely in $C_n$. A segment which meets no transition has constant $h$. For a segment meeting the transition, its endpoints $x,y$ satisfy
\[
 |h(x)-h(y)|\le \frac Cn\min\{1,d/w_n\}\le \frac{C}{n w_n^\alpha}d^\alpha=C4^\alpha d^\alpha .
\]
Conversely take the two points at $t=2-w_n$ and $t=2+w_n$ with the same angular coordinate. Their distance is at most $2w_n$ and their $h$-values differ by $\log((1+(n+1)^2)/(1+n^2))\ge c/n$. Their $\beta$-H\"older ratios grow at least as $c_\beta n^{\beta/\alpha-1}$ for $\beta>\alpha$. In particular $h$ fails the unit-scale Lipschitz estimate. If $\log(1+\kappa)$ were Lipschitz, the derivative comparison in Corollary~\ref{cor:clean} would give precisely that estimate.

Finally every unit orbit segment starting in $B_n^{\rm ret}$ either stays in that block or enters an adjacent cylinder. A unit segment cannot traverse a length-four cylinder, so $\kappa\ge n-1$ throughout the segment. The Jacobi comparison in Proposition~\ref{prop:no-moment} gives $\log^+\|D\varphi^1_v\|\ge n-1-\log2$ on $T^1S|_{B_n^{\rm ret}}$. By \eqref{ex:retained-area}, the sums of both the derivative-moment and curvature-root-moment contributions over the retained blocks diverge.

\paragraph{Typical derivative growth on both block surfaces.}
There is a stronger dynamical conclusion on the surface of Proposition~\ref{prop:no-moment} and its modification above. Let $E^s(v)$ and $E^u(v)$ denote the lines with transverse initial data $(1,u^s(v))$ and $(1,u^u(v))$ in the coordinates of Section~\ref{pre:jacobi}, with zero component along the flow. For $m$-almost every $v$,
\begin{equation}\label{ex:green-infinite}
 \lim_{t\to\infty}\frac1t\log\|D\varphi_v^t|_{E^u(v)}\|=+\infty,
 \qquad
 \lim_{t\to\infty}\frac1t\log\|D\varphi_v^t|_{E^s(v)}\|=-\infty .
\end{equation}

Write $j_v^u$ for the unstable solution normalized by $j_v^u(0)=1$. The slope $u^u$ is nonnegative, so $j_v^u$ is positive and nondecreasing in forward time. On both surfaces, a unit geodesic segment starting in $B_n^{\rm ret}$ has $\kappa\ge n-1$ throughout. The scalar comparison in Proposition~\ref{prop:no-moment}, now with initial derivative $u^u(v)\ge0$, yields $j_v^u(1)\ge\cosh(n-1)$ on those fibers. Consequently the nonnegative observable $G(v)=\log j_v^u(1)$ has infinite integral by \eqref{ex:retained-area}. Put $T=\varphi^1$. Invariance of the unstable line and our normalization give
\[
 \log j_v^u(n)=\sum_{k=0}^{n-1}G(T^kv).
\]
The time-one map is ergodic. Apply Birkhoff's theorem to $\min(G,M)$ simultaneously for all positive integers $M$ to get $\liminf_n n^{-1}\log j_v^u(n)\ge\int\min(G,M)\,dm$. Letting $M\to\infty$ and using monotonicity between integers gives $t^{-1}\log j_v^u(t)\to+\infty$. The Sasaki expansion on the unstable line is at least $j_v^u(t)/\sqrt{1+u^u(v)^2}$.

For the stable line normalize $j_v^s(0)=1$. Reversing the segment from $v$ to $Tv$ gives $1/j_v^s(1)=j^u_{-Tv}(1)$. Since $v\mapsto -Tv$ preserves $m$, the nonnegative observable $-\log j_v^s(1)$ also has infinite integral. The same truncation argument gives $t^{-1}\log j_v^s(t)\to-\infty$. Finally, convexity gives $j_v^s(t)+|(j_v^s)'(t)|\le j_v^s(t-1)$ for $t\ge1$, as in Lemma~\ref{lem:sync}. The Sasaki norm of the image of the normalized initial Jacobi pair is bounded above by this last quantity. This proves \eqref{ex:green-infinite} directly, even though the derivative moment required by the multiplicative ergodic theorem diverges.

\appendix

\section{Flat geodesics have zero Liouville measure}
\label{sec:flat}

In this section we prove that Assumption (2) of Theorem \ref{th:general} holds under certain local condition near the zero curvature set $Z$.

We retain the assumptions and notation of Section \ref{sec:prelim} and recall that
$Z=\{x\in S:K(x)=0\}$ and $\Nf=\{v\in T^1S:\gamma_v(\R)\subset Z\}$.
For $r\ge0$ let $Z_r\coloneqq\{x\in S:d(x,Z)\le r\}$, with $d(x,\emptyset)=+\infty$. When $Z\ne\emptyset$, set $\Omega(r)\coloneqq\sup_{x\in Z_r}\sqrt{-K(x)}$.

\begin{proposition}\label{p.null}
Suppose that $Z=\emptyset$ or that for some $r_0>0$,
\begin{equation}\label{wave:integral}
 \Omega(r_0)<\infty\qquad\text{and}\qquad
 \int_0^{r_0}\frac{dr}{\Omega(r)}=\infty.
\end{equation}
Then $m(\Nf)=0$.
\end{proposition}

We remark that if $Z\ne\emptyset$, and if there exists $C>0, r_0>0$ such that 
\begin{equation}\label{e.K1}
  |K(x)|\le C d(x,Z)^2
\end{equation}
whenever $d(x,Z)\le r_0$, then \eqref{wave:integral} holds, and consequently Proposition \ref{p.null} gives $m(\Nf)=0$. Indeed, in this case one has $\Omega(r)\le\sqrt C\,r$ for $0<r\le r_0$.
Thus $\Omega(r_0)<\infty$ and
$\int_0^{r_0}dr/\Omega(r)=\infty$. \eqref{e.K1} turns out to be easy to verify. Indeed it holds under the same assumption as Corollary \ref{cor:clean}, as shown by the next proposition.

\begin{proposition}\label{p.main}
  Let $(S,g)$ be a complete connected surface without boundary, with a $C^2$ Riemannian metric and finite positive area. Suppose $K\le0$ and $K\not\equiv0$. If $\log(1+\sqrt{-K})$ is globally Lipschitz, then both Assumption (1) and (2) of Theorem \ref{th:general} hold, and consequently the geodesic flow is ergodic for its Liouville measure.
\end{proposition}
\begin{proof}
  In Corollary \ref{cor:clean} we already verified Assumption (1) of Theorem \ref{th:general}. Now we only need to verify \eqref{e.K1}. As before write $\kappa = \sqrt{-K}.$ 
  For $z\in Z$ we have $\log(1+\kappa(x))\le Ld(x,z)$. Taking the infimum over $z$ and exponentiating gives
  \[
  |K(x)|\le (e^{Ld(x,Z)}-1)^2\le L^2 e^{2L} d(x,Z)^2
  \]
  provided that $d(x,Z)\le1$. So \eqref{e.K1} holds with $C = L^2 e^{2L} $.

\end{proof}

To prove Proposition \ref{p.null}, we expand the indicator function
$f\coloneqq\mathbf1_{\Nf}$ in Fourier modes $f_k$ along the unit tangent
circles, passing to the orientation double cover of $S$ if necessary.
If $m(\Nf)>0$, the proportion $f_0(x)$ of flat directions at $x$ is
non-constant. Indeed, it has positive integral and vanishes on the
non-empty open set $\{K<0\}$. Invariance under the geodesic flow
relates the derivatives of consecutive even modes. We use the
Guillemin--Kazhdan identity to compare these derivatives and obtain
lower bounds for a sequence $(b_n)$ constructed from the $L^2$ norms
of the modes. Parseval's identity and the Cauchy--Schwarz inequality
give $\sum b_n^2<\infty$. For some $c>0$ and all sufficiently
small $r>0$, at least $1/(2r\Omega(r))$ indices $n$ satisfy $b_n\ge cr$.
Integrating this lower bound against $r\,dr$ contradicts square
summability by \eqref{wave:integral}.

A difficulty we share with Lefeuvre \cite{Lef} and Rodriguez Hertz,
Rodriguez Hertz and Wu \cite{RHW} is the lack of an a priori $L^2$
bound on the horizontal derivatives of the $f_k$. Flow invariance
gives the Fourier recurrence only in distributions.
Lefeuvre obtains additional Sobolev regularity for $f$. Rodriguez Hertz,
Rodriguez Hertz and Wu regularize each mode by the heat equation and
use finite propagation for the wave equation to estimate the resulting
error in the Fourier recurrence \cite[Sections 3--6]{RHW}.

In our setting two additional difficulties arise. The curvature may be
unbounded away from $Z$, and the metric is only $C^2$, so derivatives
of $K$ need not exist. To overcome these issues, we regularize each mode directly by the wave
equation. At time $r$, finite propagation confines the regularized modes
to $Z_r$, where $|K|\le\Omega(r)^2$. By pairing a forward wave with a
backward wave, we estimate the error in the recurrence without
differentiating $K$.

\subsection{Fourier decomposition and the Guillemin--Kazhdan identity}
\label{flat:operators}

If $Z=\emptyset$, then $\Nf=\emptyset$ and the conclusion is immediate.
Henceforth assume that $Z\ne\emptyset$. Since $Z$ is a proper closed
subset of the connected surface $S$, every neighborhood of $Z$ contains
a point of negative curvature. Thus $\Omega(r)>0$ for every $r>0$.

We first reduce to the case
of an oriented surface so that we can rotate all unit tangent circles
in a consistent direction.

If $S$ is nonorientable, let $p\colon\widehat S\to S$ be the orientation
double cover with the lifted metric. The lifted curvature is $K\circ p$ with
zero set $\widehat Z\coloneqq p^{-1}Z$. Every piecewise $C^1$ curve
from $p\hat x$ to $Z$ lifts from $\hat x$ to a curve of the same length
ending in $\widehat Z$. Conversely, projecting a curve from $\hat x$
to $\widehat Z$ preserves its length. Thus
$d(\hat x,\widehat Z)=d(p\hat x,Z)$. Since $p$ is onto, the function
$\Omega$ is unchanged, so \eqref{wave:integral} holds on the cover.
Let $\widehat m$ be the normalized Liouville measure on $T^1\widehat S$.
Since the cover doubles the area and $dp$ preserves angular measure on
each fiber, \eqref{pre:liouville} gives $(dp)_*\widehat m=m$.
The set of flat vectors on the cover is $(dp)^{-1}\Nf$, so it suffices
to prove the proposition on $\widehat S$. We now fix an orientation
and use the notation $S$ for the oriented surface.

On $X$ we write $K$ for $K\circ\pi$. Let $\langle\cdot,\cdot\rangle$ denote the inner product on $L^2(X,m)$,
linear in the first variable, and $\|\cdot\|_2$ the corresponding norm.
For $v\in X=T^1S$, let $\mathcal R_\theta v$ be the rotation of $v$
through angle $\theta$ in $T^1_{\pi v}S$. Let $V$ be the vertical
vector field generating the rotations $\mathcal R_\theta$. We also
write $V$ for the corresponding differential operator, so that
$Vu(v)=\left.\frac{d}{dt}\right|_{t=0}u(\mathcal R_t v)$ for $u\in C^1(X)$.

For $k\in\mathbb Z$ the
\emph{Fourier mode of degree $k$} of $f$ is
$$
 f_k(v)\coloneqq\frac1{2\pi}\int_0^{2\pi}
       f(\mathcal R_\theta v)e^{-ik\theta}\,d\theta.
$$
It is the $L^2(X,m)$-orthogonal projection of $f$ onto the space
$\mathcal F_k$ of functions $u$ satisfying
$u\circ\mathcal R_\theta=e^{ik\theta}u$ in $L^2$ for every $\theta\in\R$.
Equivalently, $Vu=iku$ in distributions. In a local oriented
$C^2$ orthonormal frame $(e_1,e_2)$, write $v=\cos\theta\,e_1+\sin\theta\,e_2$.
Then $V=\partial_\theta$. Each $u\in\mathcal F_k$ is represented in
this frame by $u(x,\theta)=a(x)e^{ik\theta}$. In particular,
$f_k(x,\theta)=\widehat f_k(x)e^{ik\theta}$, where $\widehat f_k(x)$
is the $k$-th Fourier coefficient of $\theta\mapsto f(x,\theta)$.

The zeroth mode
$$
 f_0(x)=\frac1{2\pi}\int_{T_x^1S}f(v)\,d\lambda_x(v)
$$
is the proportion of flat directions at $x$. Since $f\ge0$, we have
$|f_k(x,\theta)|\le f_0(x)$. Since $f_0(x)=0$ whenever $K(x)<0$, each $f_k$ is \emph{supported
over} $Z$, meaning that it vanishes outside $\pi^{-1}Z$. The involution
$v\mapsto-v$ preserves $\Nf$, so $f(x,\theta+\pi)=f(x,\theta)$ and
all odd modes vanish. Set $d\bar A\coloneqq dA_g/A_S$. Applying
Parseval's identity \cite[Chapter~4, Theorem~3.2 (i)]{SteinShakarchi}
on each unit tangent circle and integrating by \eqref{pre:liouville},
we obtain
$$
 \|f_k\|_2^2=\int_S|\widehat f_k|^2\,d\bar A,\qquad
 \sum_{k\in\mathbb Z}\|f_k\|_2^2=\|f\|_2^2=m(\Nf).
$$

We now derive a recurrence between consecutive even modes of $f$.
For this purpose we decompose the geodesic vector field $X_0$ as
$X_0=\eta_++\eta_-$, where
$$
 H\coloneqq[V,X_0],\qquad \eta_+\coloneqq\tfrac12(X_0-iH),\qquad
 \eta_-\coloneqq\tfrac12(X_0+iH).
$$
We show that $\eta_+$ raises the Fourier degree by one and $\eta_-$
lowers it by one. For a $C^1$ mode $u(x,\theta)=a(x)e^{ik\theta}$,
we first compute its derivative along parallel transport.
Write $\nabla^g e_1=\omega e_2$. If $v(t)$ is parallel along a curve
$x(t)$ with $v(0)=v$, its angle satisfies
$\theta'(t)=-\omega(x'(t))$. Hence
$$
 \left.\frac{d}{dt}\right|_{t=0}u(v(t))
 =e^{ik\theta}\big(da-ik\omega a\big)(x'(0)).
$$
We denote the \emph{horizontal derivative} of $u$ by $\nabla_k u$.
Its local representative is the complex one-form
$\nabla_k a\coloneqq da-ik\omega a$.

Rotating the frame by $\beta(x)$ replaces $\theta$ by $\theta-\beta$,
$a$ by $e^{ik\beta}a$ and $\omega$ by $\omega+d\beta$. Since
$$
 \big(d-ik(\omega+d\beta)\big)(e^{ik\beta}a)
 =e^{ik\beta}(da-ik\omega a),
$$
the pointwise norms $|u|=|a|$ and $|\nabla_k u|=|\nabla_k a|$
are well defined on $S$. The same holds for the pointwise inner
products of two modes of the same degree and of their horizontal
derivatives. We integrate these inner products against $d\bar A$ on
$S$ and use the notation $\langle\cdot,\cdot\rangle$ for the resulting
$L^2$ inner products, in agreement with \eqref{pre:liouville}.

The horizontal lifts of $e_j$ are $D_j\coloneqq e_j-\omega(e_j)\partial_\theta$
for $j=1,2$. Since the velocity of a geodesic is parallel, we have
$$
 X_0=\cos\theta\,D_1+\sin\theta\,D_2,\qquad
 H=-\sin\theta\,D_1+\cos\theta\,D_2.
$$
Substituting $D_j u=e^{ik\theta}\nabla_k a(e_j)$ gives
$$
 \eta_\pm u=\tfrac12 e^{i(k\pm1)\theta}
       \big(\nabla_k a(e_1)\mp i\nabla_k a(e_2)\big).
$$
Since $X_0$ and $V$ preserve $m$, their bracket $H$ has zero divergence
with respect to $m$. Thus the formal adjoints satisfy $\eta_\pm^*=-\eta_\mp$.

We now use the invariance of $f$. For every compactly supported $C^1$
test function $\psi$, the integral $\int_X f\,(\psi\circ\varphi^t)\,dm$
is independent of $t$. Differentiating at $t=0$ gives $X_0f=0$ in
distributions. In particular, for every compactly supported $C^2$ mode
$q$ of degree $2j+1$, orthogonality of the Fourier modes gives
$$
 0=\langle f,X_0q\rangle
   =\langle f_{2j},\eta_-q\rangle+\langle f_{2j+2},\eta_+q\rangle .
$$
By the adjoint formulas, we obtain the distributional recurrence
\begin{equation}\label{wave:recurrence}
 \eta_+f_{2j}+\eta_-f_{2j+2}=0,\qquad j\ge0.
\end{equation}

To compare the $L^2$ norms of $\eta_+u$ and $\eta_-u$ for a mode
$u\in\mathcal F_k$, we require one square-integrable horizontal
derivative of $u$. For a compactly supported $C^2$ mode the local
formulas for $\eta_\pm$ give
\begin{equation}\label{wave:energy}
 \|\nabla_k u\|_2^2=2\|\eta_+u\|_2^2+2\|\eta_-u\|_2^2.
\end{equation}
Compactly supported $C^2$ modes of degree $k$ are dense in
$\mathcal F_k$ by a partition of unity and approximation of their local
coefficients in $L^2$. Integration by parts against compactly supported
test sections shows that $\nabla_k$ is closable in $L^2$. Thus the
completion $\mathcal V_k$ of these modes in the norm
$\|u\|_{\mathcal V_k}^2\coloneqq\|u\|_2^2+\|\nabla_k u\|_2^2$
is a subspace of $\mathcal F_k$. We continue to write $\nabla_k$ for
its closure, with domain $\mathcal V_k$.
On compact subsets of a coordinate
chart the form norm is equivalent to the $H^1$ norm of the local
coefficient, since $\omega$ is locally bounded. The same approximation
in $H^1$ therefore shows that every compactly supported mode with
$H^1_{\rm loc}$ coefficients belongs to $\mathcal V_k$.
By \eqref{wave:energy}, $\eta_\pm$ extend to bounded maps
$\mathcal V_k\to\mathcal F_{k\pm1}$ and the identity holds on $\mathcal V_k$.
By density, $\langle\eta_\pm p,q\rangle=-\langle p,\eta_\mp q\rangle$
for $p\in\mathcal V_k$ and $q\in\mathcal V_{k\pm1}$.
We write $\eta_\pm^*$ for the formal $L^2$ adjoints.

Since we cannot assume that $f_k\in\mathcal V_k$, we will apply the
following comparison to regularizations of the $f_k$, allowing an
error at each step of the recurrence.

\begin{lemma}\label{flat:propagation}
The following hold.

\noindent\textup{(i)} For every $u\in\mathcal V_k$ with $k\ne0$, we have
$\sqrt{-K}\,u\in L^2(X,m)$ and
$$
 \|\eta_+u\|_2^2-\|\eta_-u\|_2^2
 =-\frac{k}{2}\int_X K|u|^2\,dm.
$$
For $u\in\mathcal V_0$ the two norms are equal.
In particular, $\|\eta_+u\|_2\ge\|\eta_-u\|_2$ for every
$u\in\mathcal V_k$ with $k\ge0$.

\noindent\textup{(ii)} Let $u_{2j}\in\mathcal V_{2j}$ for $0\le j\le n$ and set
$R_j\coloneqq\eta_+u_{2j}+\eta_-u_{2j+2}$ for $0\le j<n$. Then
$$
 \|\eta_+u_0\|_2\le\|\eta_+u_{2n}\|_2+\sum_{j=0}^{n-1}\|R_j\|_2.
$$
\end{lemma}

\begin{proof}
For \textup{(i)}, we first derive the Guillemin--Kazhdan identity
\cite{GK} for a compactly supported $C^2$ mode $u$ of degree $k$.
Writing $\omega_j\coloneqq\omega(e_j)$
and using $[e_1,e_2]=-\omega_1e_1-\omega_2e_2$ and
$d\omega(e_1,e_2)=-K$, we obtain
\begin{align*}
 [D_1,D_2]&=-\omega_1D_1-\omega_2D_2+KV,\\
 [X_0,H]&=[D_1,D_2]+\omega_1D_1+\omega_2D_2=KV.
\end{align*}
Thus $[\eta_+,\eta_-]u=\tfrac i2 KV u=-\tfrac k2 Ku$.
Pairing with $u$ and integrating by parts gives the identity.

We extend the identity to $\mathcal V_k$ by density. For $k=0$
this follows from the continuity of $\eta_\pm$ on $\mathcal V_0$.
For $k\ne0$, the identity, \eqref{wave:energy} and $K\le0$ give
$$
 |k|\,\|\sqrt{-K}\,u\|_2^2
 =2\bigl|\,\|\eta_+u\|_2^2-\|\eta_-u\|_2^2\,\bigr|
 \le\|\nabla_k u\|_2^2.
$$
Thus $u\mapsto\sqrt{-K}\,u$ extends to a bounded map
$\mathcal V_k\to L^2(X,m)$. Local boundedness of $K$ identifies
the extension with pointwise multiplication. Hence the curvature integral also
passes to the limit. The comparison for $k\ge0$ follows from $K\le0$.

For \textup{(ii)}, we apply the comparison in \textup{(i)} at degree $2j+2$. By the definition of $R_j$,
$$
 \|\eta_+u_{2j}\|_2
 \le\|\eta_-u_{2j+2}\|_2+\|R_j\|_2
 \le\|\eta_+u_{2j+2}\|_2+\|R_j\|_2.
$$
Summing over $0\le j<n$ proves the lemma.
\end{proof}

In Lemma \ref{flat:propagation}~\textup{(ii)} we will take $u_{2j}$ to be
the regularization of $f_{2j}$ at a common scale $r$. We need bounds
for $\|\eta_+u_{2n}\|_2$ and $\sum_{j=0}^{n-1}\|R_j\|_2$ in terms of
$r$ and the $L^2$ norms of the original modes.

\subsection{Wave regularization and finite propagation}
\label{flat:regularization}

We use the wave equation to approximate the identity in $L^2$ while
gaining one horizontal derivative. At time $r$, finite propagation
keeps the regularization of $f_k$ and its horizontal derivative
supported over $Z_r$, where $|K|\le\Omega(r)^2$.

Let $L_k\coloneqq\nabla_k^*\nabla_k$ be the non-negative self-adjoint
operator on $\mathcal F_k$ associated with the closed quadratic form
$u\mapsto\|\nabla_k u\|_2^2$ on $\mathcal V_k$. By the representation
theorem for closed forms and the spectral theorem
\cite[Theorems~2.14 and~3.6]{Teschl}, we have
$D(\sqrt{L_k})=\mathcal V_k$ and
$\|\sqrt{L_k}u\|_2=\|\nabla_k u\|_2$. In a local oriented $C^2$
orthonormal frame, $L_k$ acts on the coefficient $a$ of a mode as
$(d-ik\omega)^*(d-ik\omega)a$, where the adjoint is taken with
respect to $g$ and $d\bar A$. Its principal part is that of $d^*d$,
with locally Lipschitz coefficients. Since $\omega$ is $C^1$, the
coefficients of the lower-order terms are locally bounded.

Define
$$
 B_{k,s}\coloneqq\frac{\sin(s\sqrt{L_k})}{\sqrt{L_k}},\qquad
 Q_{k,r}\coloneqq\frac1r B_{k,r},\quad r>0,
$$
where the multiplier defining $B_{k,s}$ takes the value $s$ at zero.

We take $u\in\mathcal F_k$ as the initial velocity and set
$w(s)\coloneqq B_{k,s}u$. The spectral theorem gives
$w'(s)=\cos(s\sqrt{L_k})u$ and
$\sqrt{L_k}w(s)=\sin(s\sqrt{L_k})u$. In particular,
$w\in C(\R;\mathcal V_k)\cap C^1(\R;\mathcal F_k)$.
For each $q\in\mathcal V_k$, differentiating the spectral integral for
$\langle w'(s),q\rangle$ gives
$$
 \frac{d}{ds}\langle w'(s),q\rangle
 =-\langle\sqrt{L_k}w(s),\sqrt{L_k}q\rangle
 =-\langle\nabla_k w(s),\nabla_k q\rangle .
$$
Thus $w$ solves $w''+L_kw=0$ in $\mathcal V_k^*$ with $w(0)=0$ and
$w'(0)=u$. Its energy is
$\mathcal E_k(s)\coloneqq\|w'(s)\|_2^2+\|\nabla_k w(s)\|_2^2$.

We prove conservation of energy and finite propagation for this wave.
The latter means that by time $s\ge0$ the wave travels at most distance
$s$ from the support of its initial velocity in the base.
For the corresponding argument on closed surfaces see
\cite[Sections~5.1--5.2]{RHW}.

\begin{lemma}
\label{flat:wave}
Let $u\in\mathcal F_k$ and $w(s)\coloneqq B_{k,s}u$. For $s\ge0$ we have
$$
 \|w(s)\|_2\le s\|u\|_2,\qquad \mathcal E_k(s)=\mathcal E_k(0)=\|u\|_2^2.
$$
In particular, $Q_{k,r}u\to u$ in $L^2$ as $r\to0$ and
$\|\eta_\pm Q_{k,r}u\|_2\le r^{-1}\|u\|_2$.
If $u$ is supported over a non-empty closed set $E\subset S$, then
$w(s)$ and $w'(s)$ are supported over $E_s\coloneqq\{x\in S:d(x,E)\le s\}$
and $\supp\nabla_k w(s)\subset E_s$.
\end{lemma}

\begin{proof}
\noindent\emph{Step 1. Wave estimates.}
Since $|\sin t|\le |t|$, the multiplier of $B_{k,s}$ is bounded by
$s$. The spectral theorem also gives
$$
 \|w'(s)\|_2^2+\|\nabla_k w(s)\|_2^2
 =\|\cos(s\sqrt{L_k})u\|_2^2+\|\sin(s\sqrt{L_k})u\|_2^2
 =\|u\|_2^2.
$$
Since $w'(0)=u$ in $L^2$, we have $w(r)/r\to u$ in $L^2$.
The derivative bound now follows from \eqref{wave:energy}.

\smallskip\noindent\emph{Step 2. Finite propagation.}
We show that the energy outside $E_s$ vanishes at time $s$.
For this purpose we use the bounded Lipschitz weight
$$
 W(s,x)\coloneqq\min\{(d(x,E)-s)_+,1\}.
$$
It is positive precisely outside $E_s$ and satisfies
$\partial_s W+|d_xW|\le0$ almost everywhere, since $d(\cdot,E)$
is $1$-Lipschitz.

To justify differentiation, let $u_N\coloneqq\mathbf1_{[0,N]}(L_k)u$ and
$w_N(s)\coloneqq B_{k,s}u_N$. The spectral cutoff gives
$w_N(s)\in D(L_k)$ and $w_N'(s)\in\mathcal V_k$. For a compactly
supported $C^2$ mode $p$, the product $Wp$ has compactly supported
$H^1$ coefficients and satisfies
$\nabla_k(Wp)=W\nabla_k p+d_xW\otimes p$. Since $W$ and $|d_xW|$
are bounded by one, multiplication by $W(s,\cdot)$ preserves
$\mathcal V_k$ and the product rule extends by density.
Testing the wave equation against $Ww_N'$ gives
$$
 \langle w_N'',Ww_N'\rangle
 =-\langle\nabla_k w_N,W\nabla_k w_N'\rangle
  -\langle\nabla_k w_N,d_xW\otimes w_N'\rangle.
$$
Since $|w_N'|$ and $|\nabla_k w_N|$ are independent of the fiber
angle, the energy density $\mathcal D_N\coloneqq|w_N'|^2+|\nabla_k w_N|^2$
is a function on $S$ at each time. The weighted energy
$\int_S W\mathcal D_N\,d\bar A$ is locally absolutely continuous in $s$,
and for almost every $s$,
\begin{align*}
 \frac d{ds}\int_S W\mathcal D_N\,d\bar A
 &=\int_S(\partial_sW)\mathcal D_N\,d\bar A
   -2\operatorname{Re}\langle\nabla_k w_N,d_xW\otimes w_N'\rangle\\
 &\le\int_S(\partial_sW+|d_xW|)\mathcal D_N\,d\bar A\le0.
\end{align*}
Here we used $2|\nabla_k w_N||w_N'|\le\mathcal D_N$.

The spectral projection need not preserve the support of $u$.
We therefore retain the initial energy until we pass to the limit.
For each $s\ge0$,
$$
 \int_S W(s,\cdot)\mathcal D_N(s,\cdot)\,d\bar A
 \le\int_S W(0,\cdot)|u_N|^2\,d\bar A
 \longrightarrow\int_S W(0,\cdot)|u|^2\,d\bar A=0.
$$
By energy conservation for the wave with initial velocity $u_N-u$, both $w_N'(s)$ and
$\nabla_k w_N(s)$ converge in $L^2$ to the corresponding derivatives
of $w(s)$. Hence $w'(s)$ and $\nabla_k w(s)$ vanish outside $E_s$.
The same holds for $w(s)=\int_0^s w'(\tau)\,d\tau$ since
$E_\tau\subset E_s$ for $0\le\tau\le s$.
\end{proof}

We now apply Lemma \ref{flat:wave} to $f_k$. Set
$u_k(r)\coloneqq Q_{k,r}f_k$. Then $u_k(r)\to f_k$ in $L^2$ as
$r\to0$, and since $f_k$ is supported over $Z$, we have
$$
 \|\nabla_k u_k(r)\|_2\le\frac{\|f_k\|_2}{r},\qquad
 \pi(\supp u_k(r))\cup\supp\nabla_k u_k(r)\subset Z_r.
$$

\subsection{The commutator estimate}\label{flat:commutator}

We estimate the error in \eqref{wave:recurrence} after regularization.
Both terms in the recurrence have degree $2j+1$, but the two input
modes evolve under different wave operators. For $j\ge0$ and $r>0$,
the failure of the two regularized terms to cancel is measured by
$$
 R_j(r)\coloneqq\eta_+Q_{2j,r}f_{2j}+\eta_-Q_{2j+2,r}f_{2j+2}.
$$

\begin{lemma}\label{flat:commute}
For every $j\ge0$ and $r>0$ with $\Omega(r)<\infty$, we have
\begin{equation}\label{wave:estimate}
 \|R_j(r)\|_2\le C(j+1)r\Omega(r)^2
          \big(\|f_{2j}\|_2+\|f_{2j+2}\|_2\big)
\end{equation}
with an absolute constant $C$.
\end{lemma}

We evolve the two input modes forward from time zero and a common test
mode backward from time $r$. At time zero the two pairings cancel by
\eqref{wave:recurrence}. At time $r$ their sum gives $r$ times the pairing
of $R_j(r)$ with the test mode. The compact support of the backward wave lets us use local
elliptic regularity to differentiate the pairings. The support of the
forward waves confines the resulting curvature terms to $Z_r$.

\begin{proof}
\noindent\emph{Step 1. Pairing the forward and backward waves.}
Fix $\ell\coloneqq2j+1$ and a compactly supported $C^2$ mode $h$ of
degree $\ell$. We test $R_j(r)$ against $h$. For the two input
degrees $k=2j,2j+2$, write $A_{2j}\coloneqq\eta_+$ and
$A_{2j+2}\coloneqq\eta_-$. Thus both $A_k$ take values in degree
$\ell$. The recurrence \eqref{wave:recurrence} gives
$$
 \sum_{k\in\{2j,2j+2\}}\langle f_k,A_k^*q\rangle=0
 \qquad\text{for every }q\in\mathcal V_\ell.
$$
Indeed, the identity holds for compactly supported $C^2$ test modes
and extends by density since \eqref{wave:energy} bounds
$\|A_k^*q\|_2$ by $\|\nabla_\ell q\|_2$.

For $0\le s\le r$ set
$$
 w_k(s)\coloneqq B_{k,s}f_k,\qquad v(s)\coloneqq B_{\ell,r-s}h .
$$
We have $w_k(0)=0$, $w_k'(0)=f_k$, $v(r)=0$ and $v'(r)=-h$.
To isolate $f_k$ at $s=0$ and $h$ at $s=r$, consider
$$
 I_k(s)\coloneqq\langle w_k'(s),A_k^*v(s)\rangle
                     -\langle A_kw_k(s),v'(s)\rangle.
$$
Then $I_k(0)=\langle f_k,A_k^*v(0)\rangle$ and
$I_k(r)=r\langle A_ku_k(r),h\rangle$. Since the same $v(0)\in\mathcal V_\ell$
occurs in both pairings, \eqref{wave:recurrence} gives
$I_{2j}(0)+I_{2j+2}(0)=0$. Hence
$$
 r\langle R_j(r),h\rangle
   =\sum_{k\in\{2j,2j+2\}}\big(I_k(r)-I_k(0)\big).
$$

\smallskip\noindent\emph{Step 2. A formula for $I_k'(s)$.}
Fix one of the two degrees $k$ and write
$\epsilon\coloneqq\ell-k\in\{-1,1\}$, $A\coloneqq A_k$ and $w\coloneqq w_k$.
We show that
\begin{equation}\label{wave:pairing}
 I_k'(s)=-\epsilon\ell\langle KAw,v\rangle
          -\epsilon k\langle Kw,A^*v\rangle .
\end{equation}

\smallskip\noindent\emph{Step 2.1. Regularity of the backward wave.}
We show that $q(s)\coloneqq A^*v(s)$ belongs to $\mathcal V_k$,
so that we can test the weak wave equation for $w$ against $q(s)$.
By Lemma \ref{flat:wave}, the support of $v(s)$ in the base stays in
the closed $r$-neighborhood of $\pi(\supp h)$, which is compact by
completeness. Since $h$ is a compactly supported $C^2$ mode, integration
by parts gives $h\in D(L_\ell)$. The spectral theorem and Lemma
\ref{flat:wave} give
$$
 L_\ell v(s)=B_{\ell,r-s}L_\ell h\in\mathcal V_\ell.
$$

Since $v(s)\in\mathcal V_\ell$, the lower-order terms in the local
expression for $L_\ell v(s)$ in Section \ref{flat:regularization}
belong to $L^2_{\rm loc}$. Moving them to the right hand side and
applying the interior $H^2$ estimate \cite[Theorem~8.8]{GT} to the
real and imaginary parts
gives $v(s)\in H^2_{\rm loc}$. Since $A^*$ is a first-order operator
with $C^1$ coefficients, $A^*v(s)$ has compact support and $H^1_{\rm loc}$
coefficients. Thus $q(s)\in\mathcal V_k$ by the approximation argument
in Section~\ref{flat:operators}.

We next use the time regularity of the backward wave. Since
$L_\ell h\in\mathcal F_\ell$, the spectral theorem gives
$$
 v'(s)=-\cos((r-s)\sqrt{L_\ell})h,\qquad
 v''(s)=-B_{\ell,r-s}L_\ell h
$$
with both derivatives continuous in $\mathcal V_\ell$. By
\eqref{wave:energy}, $q$ is therefore twice continuously differentiable
in $\mathcal F_k$, with $q''=-A^*L_\ell v$.

\smallskip\noindent\emph{Step 2.2. Differentiating the pairing.}
Since $v'\in\mathcal V_\ell$, adjointness gives
$I_k=\langle w',q\rangle-\langle w,q'\rangle$.
To differentiate $\langle w',q\rangle$ at $s$, we first hold $q(s)$
fixed and use the weak wave equation for $w$. The remaining difference
quotient is $\langle w'(s+t),(q(s+t)-q(s))/t\rangle$. Its limit
$\langle w'(s),q'(s)\rangle$ cancels the corresponding term from
differentiating $\langle w,q'\rangle$. Since $L_\ell v\in\mathcal V_\ell$
by Step~2.1, we may use adjointness once more to obtain
\begin{align*}
 I_k'(s)
 &=-\langle\nabla_k w,\nabla_k q\rangle-\langle w,q''\rangle =\langle Aw,L_\ell v\rangle
       -\langle\nabla_k w,\nabla_k(A^*v)\rangle .
\end{align*}

\smallskip\noindent\emph{Step 2.3. Cancellation of the second-order terms.}
Polarizing \eqref{wave:energy} and the identity in Lemma
\ref{flat:propagation}~\textup{(i)} gives, for all $p,q\in\mathcal V_k$,
$$
 \langle\nabla_k p,\nabla_k q\rangle
 =4\langle Ap,Aq\rangle+\epsilon k\int_X Kp\overline q\,dm,
$$
where we omit the curvature term for $k=0$. For $k\ne0$ the integral
is finite since $\sqrt{-K}\,p$ and $\sqrt{-K}\,q$ belong to $L^2$.

In degree $\ell$ we use $A^*$, which shifts the degree by $-\epsilon$. Since
$A^*v\in\mathcal V_k$ by Step~2.1 and $v$ has compact support, for
every $p\in\mathcal V_\ell$ we obtain
$$
 \langle p,L_\ell v\rangle
 =4\langle A^*p,A^*v\rangle-\epsilon\ell\langle p,Kv\rangle
 =\langle p,4AA^*v-\epsilon\ell Kv\rangle .
$$
Thus $L_\ell v=4AA^*v-\epsilon\ell Kv$ by density.
We substitute this expression into the formula for $I_k'(s)$ in
Step~2.2 and apply the polarized identity in degree $k$ to $w$ and
$A^*v$. The two terms
$4\langle Aw,AA^*v\rangle$ cancel, leaving precisely the curvature
terms in \eqref{wave:pairing}. Here $Kw$ and $KAw$ belong to $L^2$
by finite propagation and the bound on $K$ in $Z_r$.
Placing $A^*$ on $v$ avoids differentiating $Kw$.
Both terms in \eqref{wave:pairing} are continuous in $s$ since $w$ and
$v$ are continuous in $\mathcal V_k$ and $\mathcal V_\ell$, respectively,
and $K$ is bounded on the fixed compact set supporting $v$.

\smallskip\noindent\emph{Step 3. Estimating the error by finite propagation.}
We now use the support of the forward wave. Both $w(s)$ and $Aw(s)$
are supported over $Z_s\subset Z_r$, where $|K|\le\Omega(r)^2$.
By Lemma \ref{flat:wave} and \eqref{wave:energy},
\begin{align*}
 |\langle KAw,v\rangle|
 &\le\Omega(r)^2\|Aw\|_2\|v\|_2
 \le (r-s)\Omega(r)^2\|f_k\|_2\|h\|_2,\\
 |\langle Kw,A^*v\rangle|
 &\le\Omega(r)^2\|w\|_2\|A^*v\|_2
 \le s\Omega(r)^2\|f_k\|_2\|h\|_2 .
\end{align*}
Substituting these bounds into \eqref{wave:pairing} and using
$k,\ell\le 2j+2$, we obtain
$|I_k'(s)|\le 2(j+1)r\Omega(r)^2\|f_k\|_2\|h\|_2$ for $0\le s\le r$.
Integrating over $[0,r]$, summing over the two input degrees and
dividing by $r$ as in Step 1 gives \eqref{wave:estimate} by density of
the test modes in $\mathcal F_\ell$.
\end{proof}

\subsection{Proof of Proposition \ref{p.null}}\label{flat:conclusion}

Suppose that $m(\Nf)>0$ and set $F_j\coloneqq\|f_{2j}\|_2$ for $j\ge0$.
We first compare the regularized modes of degrees zero and $2n$ at
a common scale $r$. We then use the comparison for all $n$ with
$nr\Omega(r)\le1$ and integrate in $r$ to contradict Parseval's identity.

\smallskip\noindent\emph{Step 1. A lower bound at degree zero.}
We show that there exist $c,r_1>0$ such that
$\|\eta_+u_0(r)\|_2\ge c$ for every $0<r\le r_1$.
Since $\int_S f_0\,d\bar A=m(\Nf)>0$ and $f_0$ vanishes on the
non-empty open set $\{K<0\}$, the function $f_0$ is non-constant.
By \eqref{wave:energy} and Lemma \ref{flat:propagation}~\textup{(i)}
at degree zero, $\|\nabla_0u_0(r)\|_2=2\|\eta_+u_0(r)\|_2$.
If the lower bound failed, there would be a sequence $r_j\downarrow0$
such that $\nabla_0u_0(r_j)\to0$ in $L^2$. Since $u_0(r_j)\to f_0$
in $L^2$ by Lemma \ref{flat:wave} and $\nabla_0$ is closed, we would
have $f_0\in\mathcal V_0$ and $\nabla_0f_0=0$. At degree zero
$\nabla_0$ is the weak differential on $S$, so $f_0$ would be constant
almost everywhere on the connected surface $S$, a contradiction.

\smallskip\noindent\emph{Step 2. Propagation to degree $2n$.}
Fix $n\ge1$ and $0<r\le\min\{r_0,r_1\}$. We use the
same time $r$ for all modes up to degree $2n$. By Step 1 and Lemmas
\ref{flat:propagation}~\textup{(ii)} and \ref{flat:wave},
$$
 c\le\|\eta_+u_{2n}(r)\|_2+\sum_{j=0}^{n-1}\|R_j(r)\|_2
 \le\frac{F_n}{r}+\sum_{j=0}^{n-1}\|R_j(r)\|_2 .
$$
By \eqref{wave:estimate}, each $F_j$ occurs in at most two error
terms, with total weight at most $2(j+1)$ after factoring out
$Cr\Omega(r)^2$. Enlarging the absolute constant $C$, we obtain
\begin{equation}\label{wave:chain}
 c\le\frac{F_n}{r}+Cr\Omega(r)^2\sum_{j=0}^n(j+1)F_j .
\end{equation}
The constants $c,C,r_1$ are independent of $n$ and $r$.

\smallskip\noindent\emph{Step 3. Construction of a square-summable sequence.}
We use \eqref{wave:chain} to bound a single sequence $(b_n)_{n\ge1}$
from below at every sufficiently small scale $r$. Multiplying
\eqref{wave:chain} by $r$ gives
$$
 cr\le F_n+Cr^2\Omega(r)^2\sum_{j=0}^n(j+1)F_j .
$$
For $nr\Omega(r)\le1$ we have $r^2\Omega(r)^2\le n^{-2}$. Thus the
sequence
$$
 b_n\coloneqq F_n+\frac{C}{n^2}\sum_{j=0}^n(j+1)F_j,\qquad n\ge1,
$$
is independent of $r$ and satisfies $b_n\ge cr$ whenever
$0<r\le\min\{r_0,r_1\}$ and $nr\Omega(r)\le1$.

By Parseval's identity, $\sum_{j\ge0}F_j^2<\infty$. To control the
second term in $b_n$, we use the Cauchy--Schwarz inequality to obtain
$$
 \left(\frac1{n^2}\sum_{j=0}^n(j+1)F_j\right)^2
 \le\frac{3}{n^2}\sum_{j=0}^n(j+1)F_j^2.
$$
After summing over $n$ and interchanging the sums on the right, the
coefficient of $F_j^2$ is $3(j+1)\sum_{n\ge\max\{1,j\}}n^{-2}$.
This is bounded independently of $j$, so $\sum_{n\ge1}b_n^2<\infty$.

\smallskip\noindent\emph{Step 4. Counting Fourier degrees.}
Choose $0<r_*\le\min\{r_0,r_1\}$ such that $r_*\Omega(r_0)\le1/2$.
Since $\Omega$ is positive and non-decreasing, $1/\Omega$ is bounded
on $[r_*,r_0]$. Hence \eqref{wave:integral} gives
$\int_0^{r_*}dr/\Omega(r)=\infty$. For each $0<r\le r_*$ we have
$r\Omega(r)\le1/2$, so Step~3 gives
$$
 \#\{n\ge1:b_n\ge cr\}
 \ge\left\lfloor\frac1{r\Omega(r)}\right\rfloor
 \ge\frac1{2r\Omega(r)}.
$$
Writing $b_n^2=2c^2\int_0^{b_n/c}r\,dr$ and applying Tonelli's theorem
gives the layer-cake formula
$$
 \sum_{n\ge1}b_n^2
 =2c^2\int_0^\infty r\,\#\{n\ge1:b_n\ge cr\}\,dr
 \ge c^2\int_0^{r_*}\frac{dr}{\Omega(r)}=\infty.
$$
This contradicts the square summability proved in Step~3. \qed

\end{document}